\documentclass[11pt]{article}
\usepackage[T1]{fontenc}
\usepackage{lmodern,microtype,amsmath,amssymb,amsthm,mathtools,booktabs,array,enumitem,tikz,xcolor}
\usepackage[letterpaper,margin=1.02in]{geometry}
\usepackage[font=small,labelfont=bf]{caption}
\usepackage[colorlinks,linkcolor=ink,citecolor=ink,urlcolor=ink]{hyperref}
\usetikzlibrary{arrows.meta,positioning,calc,fit}
\definecolor{ink}{HTML}{22516A}\definecolor{warm}{HTML}{9C4A22}
\definecolor{pale}{HTML}{E8F2F5}\definecolor{gold}{HTML}{FBEEE5}
\newtheorem{theorem}{Theorem}[section]
\newtheorem{proposition}[theorem]{Proposition}\newtheorem{lemma}[theorem]{Lemma}
\newtheorem{corollary}[theorem]{Corollary}
\newtheorem*{theorem*}{Theorem}
\theoremstyle{definition}\newtheorem{definition}[theorem]{Definition}\newtheorem*{gridremark}{Remark}\newtheorem{conjecture}[theorem]{Conjecture}\newtheorem{question}[theorem]{Question}
\newcommand{\R}{\mathbb R}
\newtheorem{example}[theorem]{Example}
\newcommand{\sh}{\operatorname{sh}}
\newcommand{\Des}{\operatorname{Des}}\newcommand{\SYT}{\operatorname{SYT}}
\newcommand{\ch}{\operatorname{ch}}\newcommand{\End}{\operatorname{End}}

\newcommand{\transpose}{\mathsf t}
\newcommand{\cA}{\mathcal A}
\newcommand{\Gax}{\textup{(G)}}\newcommand{\Pax}{\textup{(P)}}
\newcommand{\Uax}{\textup{(U)}}\newcommand{\Cax}{\textup{(C)}}

\newcommand{\tinytableau}[2]{\begingroup\setlength{\arraycolsep}{2pt}\renewcommand{\arraystretch}{.72}\scriptstyle\begin{array}{|c|c|}\hline 1&#1\\\hline #2&4\\\hline\end{array}\endgroup}
\newcommand{\lead}[1]{\par\smallskip\noindent\textbf{#1.}\ }
\setlist{topsep=4pt,itemsep=2pt,parsep=0pt}
\hypersetup{pdftitle={Positive bases of the symmetric group algebra},pdfauthor={Pavlo Pylyavskyy}}
\title{\bfseries Positive bases of the symmetric group algebra}
\author{Pavlo Pylyavskyy}
\date{}
\begin{document}
\maketitle
\begin{abstract}
The Kazhdan--Lusztig basis $C_w=C'_w(1)$ of the symmetric group algebra is unitriangular with respect to length and has coatom coefficients equal to one. In this basis, left and right multiplication by $1+s_i$ have nonnegative matrices. We call real bases $(A_w)_{w\in S_n}$ with these properties positive. We prove that for every positive basis the left and right cells are the Robinson--Schensted classes, the cell modules are Specht modules, and the two-sided order is dominance. The Kazhdan--Lusztig basis is the unique positive basis whose left and right $W$-graphs are bipartite. It is the only positive basis for $n\le7$, while already for $S_8$ the positive bases form a nine-dimensional cube, with the Kazhdan--Lusztig and $2$-canonical bases at opposite vertices. In every rank, coefficients equal to one in $C_w$ remain one in every positive basis.
\end{abstract}
\section{Introduction}
Kazhdan and Lusztig introduced their basis of the Hecke algebra to study representations of Coxeter groups \cite{KL}. For $S_n$, setting $q=1$ gives the group algebra basis
\[
 C_w=C'_w(1)=\sum_{u\le w}P_{u,w}(1)\,u,\qquad w\in S_n,
\]
where $\le$ is Bruhat order and $P_{u,w}(q)$ is the Kazhdan--Lusztig polynomial.

For each simple transposition $s_i=(i,i+1)$, multiplication by $1+s_i$ on either side has a nonnegative matrix in this basis \cite{KL,KL80,EW}. The nonzero off-diagonal entries give two directed graphs on permutations, one for left multiplication and one for right multiplication. Their strongly connected components are the left and right cells. In type $A$, Robinson--Schensted describes both kinds of cells, and each left cell gives an irreducible representation of $S_n$.

The usual definition of the KL basis relies on the bar involution and a bound on the degrees of the polynomials $P_{u,w}(q)$. At $q=1$ the bar involution becomes the identity and the degree information is lost. Can one recover the numbers $P_{u,w}(1)$ directly from the group ring? Goertzen and Williamson ask for a basis of minimal total weight subject to positivity conditions on all products of basis elements \cite[Question~2.7 and Problem~3.1]{GW}. Closer to our setting is their Problem~3.5, where they prescribe the form of left multiplication by $1+s_i$, leaving the nonnegative coefficients of the lower terms undetermined. We ask what is forced by nonnegativity of the matrices for multiplication by $1+s_i$ on both sides.

Bruhat order tells us which permutations occur in $C_w$. The simplest guess for the coefficients is to take each of those permutations once. The interval sums $B_w=\sum_{u\le w}u$ form a basis, but already in $S_4$ we get a negative coefficient:
\begin{equation}\label{eq:bad}
 B_{3412}(1+s_1)=B_{4312}+B_{3142}+B_{3214}-B_{3124}.
\end{equation}
Since $B_{1324}(1+s_1)=B_{3124}$, adding $B_{1324}=e+s_2$ to $B_{3412}$ cancels the negative term. The same multiplication now gives
\[
 (B_{3412}+B_{1324})(1+s_1)=B_{4312}+B_{3142}+B_{3214}.
\]
This is exactly the KL correction:
\begin{equation}\label{eq:good}
 B_{3412}+B_{1324}=C_{3412}.
\end{equation}
Since $B_{1324}=e+s_2$, the correction raises the coefficients of $e$ and $s_2$ from $1$ to $2$. However, adding $tB_{1324}$ for any $t\geq 1$ would also make this particular product nonnegative. What if we require positivity of multiplication by every $1+s_i$, both on the left and on the right? Does this force both coefficients to be exactly $2$? We will see in Example~\ref{ex:3412} that it does for every positive basis.

\begin{samepage}
For a simple reflection $s$, write $b_s=1+s$, and abbreviate $b_{s_i}$ to $b_i$. Let $\ell$ denote Coxeter length. For a real basis $\cA=(A_w:w\in S_n)$ write $a_{u,w}$ for the coefficient of $u$ in $A_w$. We call $\cA$ \emph{positive} if it satisfies the following three conditions.
\begin{description}[font=\normalfont\bfseries,leftmargin=3em,labelwidth=2.6em]
\item[(U)] $A_w=w+\sum_{\ell(u)<\ell(w)}a_{u,w}u$.
\item[(C)] $a_{sw,w}\ge1$ whenever $sw<w$, and $a_{ws,w}\ge1$ whenever $ws<w$.
\item[(G)] For every simple reflection $s$, multiplication by $b_s$, on either the left or the right, has a nonnegative matrix in the basis $\cA$.
\end{description}
\end{samepage}
We call a positive basis \emph{fully positive} if it also
satisfies \Pax: every product $A_xA_y$ is a nonnegative
linear combination of the basis elements. This is the
multiplication axiom for a positively based algebra in
the sense of Kildetoft and Mazorchuk \cite{KM}.

The KL basis is fully positive \cite[Corollary~2.14]{Springer};
see also \cite{EW} for the general Coxeter group case.
Other examples come from specializing the $p$-canonical bases at $q=1$.
One can check that these bases satisfy all our axioms
\cite[Proposition~4.2]{JW}. In particular, the nonnegativity
of their structure constants gives \Pax, so these bases
are also fully positive.

In Section~\ref{sec:generators} we show that the three
conditions above already imply quite a bit: Bruhat support,
coefficient one at every coatom, and positivity of
multiplication by the sums of elements of standard parabolic
subgroups. We conjecture that every positive basis is in fact
fully positive (Conjecture~\ref{conj:full}).

\begin{definition}\label{def:graphs}
Let $\cA$ be a positive basis. Its \emph{left $W$-graph} $\Gamma_L(\cA)$ has vertex set $S_n$. Each vertex $w$ is labelled by its left descent set $D_L(w)=\{s:sw<w\}$. Whenever $z\ne w$ and the coefficient of $A_z$ in $b_sA_w$ is positive, we draw an arrow $w\xrightarrow{s}z$ with this coefficient as its weight. We denote this coefficient by $[A_z](b_sA_w)$. The \emph{right $W$-graph} $\Gamma_R(\cA)$ is defined in the same way, using right descent sets $D_R(w)=\{s:ws<w\}$ and weights $[A_z](A_wb_s)$.

For the KL basis we recover the usual $W$-graphs at $q=1$, with the arrows labelled by the simple reflections that give rise to them. For an arbitrary positive basis, the weights are real numbers, and we do not require arrows with the same endpoints but different labels to have equal weights. The action rule in Lemma~\ref{lem:generator} is a version of Jensen's coloured $W$-graph rule \cite[Definition~4.20]{JensenABC} at $q=1$, with real weights. Unlike Stembridge \cite{Stembridge}, we do not require integrality of the weights, edge symmetry, or bipartiteness.
\end{definition}

The left, right and two-sided cells are the strongly connected components of $\Gamma_L$, $\Gamma_R$ and $\Gamma_L\cup\Gamma_R$, respectively. Recall that the Robinson--Schensted correspondence associates to each permutation $w$ a pair of standard Young tableaux, the insertion tableau $P(w)$ and the recording tableau $Q(w)$, of the same shape $\sh(w)$. Kazhdan and Lusztig showed that two permutations belong to the same left cell precisely when they have the same recording tableau \cite{KL}. Other proofs were given by Ariki using star operations and by Geck using the Murphy basis \cite{Ariki,Geck}. More recently, Jensen showed that the $p$-canonical bases, constructed using coefficients in prime characteristic, give the same cells and the same two-sided order \cite{JensenABC,JensenCell}. It turns out that the same description of cells holds for any positive basis.

\begin{theorem*}[Robinson--Schensted cells]
For any positive basis, the left cells are the fibers of $Q$ and the right cells are the fibers of $P$. The module of a left cell of shape $\lambda$ is isomorphic to $S^{\lambda^\transpose}$. The two-sided cells are ordered by dominance, with smaller shapes reachable from larger ones. Distinct left cells of the same shape are incomparable under left reachability.
\end{theorem*}

See Theorems~\ref{thm:cells}, \ref{thm:specht}, and~\ref{thm:ideal}.

How do we single out the KL basis among positive bases with the same cells? Recall that whenever $C_z$ with $z\ne w$ appears in $(1+s_i)C_w$ or $C_w(1+s_i)$, the lengths of $z$ and $w$ have opposite parity. It turns out that this condition characterizes the KL basis in every rank.

\begin{theorem*}[Parity criterion]
A positive basis is the KL basis if and only if both its left and right $W$-graphs are bipartite, or equivalently, every arrow changes length parity.
\end{theorem*}

See Theorem~\ref{thm:parity}. Another way to state this result is that the KL basis is the unique positive basis whose inversion dual is also positive (Corollary~\ref{cor:inversion}).

Bipartiteness is one of Stembridge's axioms for admissible $W$-graphs of Hecke algebra representations \cite{Stembridge}. Chmutov described the molecules of such graphs in type $A$, and Nguyen showed that every admissible cell in type $A$ is isomorphic to a KL cell \cite{Chmutov,Nguyen}. Our criterion, on the other hand, involves both $W$-graphs on the entire group algebra. This distinction is important: in $S_8$ all positive bases give the same $W$-graphs on individual cells, and the arrows that distinguish them run \emph{between} cells (Figure~\ref{fig:switch}). In higher rank even the $W$-graphs on individual cells can differ, as an example of Lanini and McNamara in $S_{12}$ shows \cite{LM}.

How much freedom do we have if we drop the parity condition? Goertzen and Williamson report that their positivity conditions determine a unique basis through $S_7$, while in $S_8$ the $2$-canonical basis provides a second example \cite[Remark~3.3]{GW}.

\begin{theorem*}[$S_8$ cube]
For $n\leq 7$ the KL basis is the unique positive basis.
The set of positive bases in $S_8$ is a nine-dimensional cube, with the KL basis and the $2$-canonical basis at opposite vertices. Every positive basis in $S_8$ is fully positive.
\end{theorem*}

See Theorem~\ref{thm:cube}.

Williamson constructed a graded upper bound $\Psi_w$ for the $p$-canonical basis, which differs from the KL element for exactly $38$ permutations in $S_8$ and none in smaller symmetric groups \cite[Proposition~4.3 and \S\S5.1--5.2]{Williamson}. His argument uses nonnegativity of the expansion in the KL basis. We do not assume this nonnegativity, yet exactly the same $38$ basis elements can vary. Our nine parameters describe how they vary together, with all parameters equal to one giving the $2$-canonical basis.
Increasing any of the nine parameters increases the total weight of the basis. Thus, for $n\leq 8$, the KL basis is the unique minimizer in Goertzen and Williamson's Problem~3.1 with the normalization $[w]A_w=1$ for every $w\in S_n$ (Corollary~\ref{cor:opt}).

Which $A_w$ are forced in arbitrary rank? If $A_w$ can vary, which coefficients are forced?

\begin{theorem*}[Rigidity]
Let $\cA$ be a positive basis of $\R[S_n]$.
\begin{enumerate}[label=\textup{(\alph*)}]
\item If $w$ avoids at least one of the patterns $2341$ and $4123$, then $A_w=C_w$.
\item If $u\leq w$ and $P_{u,w}(q)=1$, then $a_{u,w}=1$.
\end{enumerate}
\end{theorem*}

Part (b) says that $A_w-C_w$ is supported on the singular locus of
the Schubert variety $X_w$. Thus for smooth permutations we recover
the interval sums we started with, $A_w=C_w=B_w$.
See Theorems~\ref{thm:avoid2341} and~\ref{thm:local}.

In proving part~(b) we settle a conjecture of Umutabazi on smooth
Bruhat intervals, equivalently the type~$A$ case of a conjecture of
Bump and Nakasuji (Theorem~\ref{thm:two-moves}(a)).
Corollary~\ref{cor:reduced-word} describes in terms of reduced words
which coefficients are forced to be one.

Our proofs are largely elementary, using the combinatorics
of permutations and arguments in the group algebra.
The classification through $S_8$ uses the computations
in Appendix~\ref{sec:certificate}.

\paragraph{AI statement.} The author used ChatGPT and Claude in the course of this work.

\section{Consequences of positivity}\label{sec:generators}

For an element $X$ of the group algebra, we write $[z]X$ for the coefficient of $z$ in $X$, and $[A_z]X$ for the coefficient of $A_z$ in the basis $\cA$.

\begin{lemma}\label{lem:generator}
If $s\in D_L(w)$, then $sA_w=A_w$. Moreover, the elements $A_w$ with $s\in D_L(w)$ form a basis of the subspace fixed by left multiplication by $s$. If $sw>w$, then
\[
 b_sA_w=A_{sw}+\sum_{\substack{sz<z\\\ell(z)\le\ell(w)}}c^s_{z,w} A_z,
 \qquad c^s_{z,w}\ge0.
\]
The analogous statements hold for right multiplication. In particular, $A_s=b_s$.
\end{lemma}
\begin{proof}
Let $M$ be the matrix of left multiplication by $b_s$ in the basis $\cA$. Since $b_s^2=2b_s$, we have $M^2=2M$. Suppose $sw<w$. By length triangularity, the $w$-diagonal entry of $M$ is $d=1+a_{sw,w}$. By \Cax\ we have $d\ge2$, while nonnegativity of $M$ gives
\[
 d^2\le (M^2)_{w,w}=2d.
\]
Thus $d=2$.

It follows that $b_sA_w-2A_w$ is a nonnegative linear combination of basis elements and is killed by $b_s$. However, every column of $M$ is nonzero: at a descent the diagonal entry is $2$, and at an ascent the coefficient of $A_{sw}$ is $1$. Since $M$ is nonnegative, it cannot kill a nonzero nonnegative vector. Thus $b_sA_w=2A_w$, or equivalently $sA_w=A_w$. In particular, by \Uax\ we have $A_s=1+s$.

The subspace fixed by left multiplication by $s$ has dimension $n!/2$, since the coefficients of $x$ and $sx$ must agree for every $x\in S_n$. There are exactly $n!/2$ permutations $w$ with $sw<w$, so the corresponding elements $A_w$ form a basis of this subspace.

Now suppose $sw>w$. The element $b_sA_w$ belongs to the fixed subspace, and its unique term of maximal length is $sw$, with coefficient $1$. Expanding it in the basis of the fixed subspace gives the desired formula, with nonnegative coefficients by \Gax.

The proof for right multiplication is analogous.
\end{proof}

By Lemma~\ref{lem:generator}, every arrow $w\xrightarrow{s}z$ in
$\Gamma_L$ satisfies $s\notin D_L(w)$ and $s\in D_L(z)$.  Moreover, whenever $sw>w$, there is an arrow $w\xrightarrow{s}sw$ of weight one. Thus $\Gamma_L$ contains all the edges of the left weak order, and in particular is connected as an undirected graph. The analogous statements hold for $\Gamma_R$.

The diagonal entry of the matrix of multiplication by $b_s$ at $w$ is $2$ if $s$ is a descent of $w$ and $0$ otherwise. Thus the descent sets together with the arrow weights determine the generator matrices. 

\begin{figure}[ht]
\centering
\begin{tikzpicture}[x=1.04cm,y=1cm,>=Stealth,
  word/.style={draw=ink,rounded corners=2pt,minimum width=1.08cm,inner ysep=3pt},
  even/.style={word,fill=pale},odd/.style={word,fill=gold},
  arrow/.style={->,draw=ink,semithick},lbl/.style={font=\scriptsize,inner sep=1pt,fill=white}]
\node[even] (e) at (0,0) {$123$};
\node[odd] (a) at (2.1,.7) {$213$}; \node[odd] (b) at (2.1,-.7) {$132$};
\node[even] (c) at (5.0,.7) {$312$}; \node[even] (d) at (5.0,-.7) {$231$};
\node[odd] (f) at (7.1,0) {$321$};
\draw[arrow] (e)--node[lbl,above,sloped] {$s_1$}(a);
\draw[arrow] (e)--node[lbl,below,sloped] {$s_2$}(b);
\draw[arrow] (a) to[bend left=15] node[lbl,above] {$s_2$}(c);
\draw[arrow] (c) to[bend left=15] node[lbl,below] {$s_1$}(a);
\draw[arrow] (b) to[bend left=15] node[lbl,above] {$s_1$}(d);
\draw[arrow] (d) to[bend left=15] node[lbl,below] {$s_2$}(b);
\draw[arrow] (c)--node[lbl,above,sloped] {$s_1$}(f);
\draw[arrow] (d)--node[lbl,below,sloped] {$s_2$}(f);
\end{tikzpicture}
\caption{The left $W$-graph of the KL basis in $S_3$, arranged by Coxeter length.}\label{fig:s3}
\end{figure}
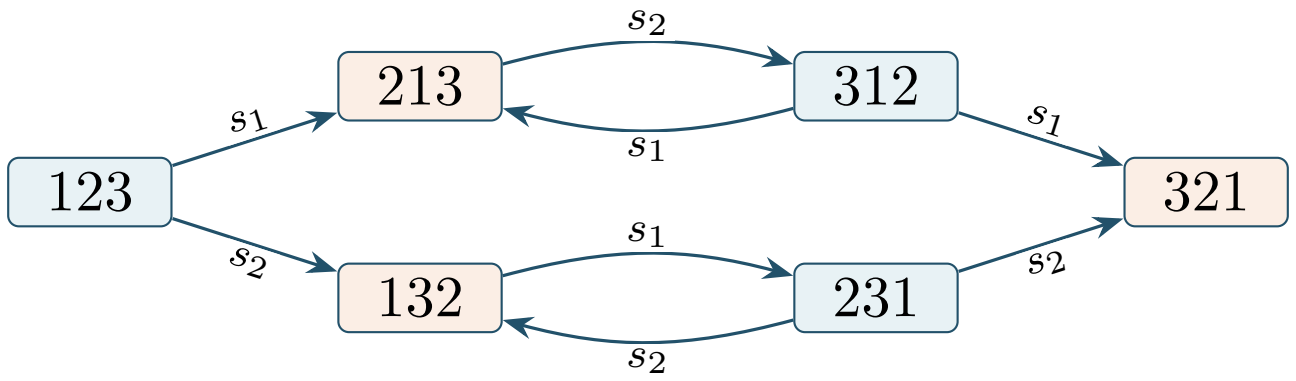

\begin{example}
Consider the $W$-graph in Figure~\ref{fig:s3}. The blue vertices have even length and the tan vertices have odd length. Every arrow has weight one. The labels on the arrows entering a vertex give its left descent set. The two $s_1$-arrows leaving $312$ give
\[
 b_1C_{312}=C_{213}+C_{321}.
\]
The graph has two left cells of size two, $\{213,312\}$ and $\{132,231\}$, and two singleton left cells. If we add the arrows of the right $W$-graph, the middle four vertices form a single two-sided cell. 
\end{example}

\begin{lemma}\label{lem:descents}
If there is an arrow from $w$ to $z$ in $\Gamma_L$, then
$D_R(w)\subseteq D_R(z)$. Similarly, if there is an arrow from
$w$ to $z$ in $\Gamma_R$, then $D_L(w)\subseteq D_L(z)$.
In particular, right descents are constant on each left cell,
and left descents are constant on each right cell.
\end{lemma}

\begin{proof}
Suppose there is a left arrow $w\xrightarrow{s}z$, and let
$t\in D_R(w)$. By Lemma~\ref{lem:generator}, we have $A_wt=A_w$,
and hence
\[
 (b_sA_w)t=b_s(A_wt)=b_sA_w.
\]
By the same lemma, the subspace fixed by right multiplication
by $t$ has a basis consisting of the elements $A_x$ with
$t\in D_R(x)$. Since $A_z$ occurs in $b_sA_w$, we must have
$t\in D_R(z)$. Thus $D_R(w)\subseteq D_R(z)$.

The right-hand statement follows by the same argument.
Since any two vertices in a cell are reachable from each
other, the corresponding descent sets must be equal.
\end{proof}

\begin{proposition}\label{prop:support}
Condition \Uax\ together with either left or right generator
positivity implies that $\operatorname{supp}A_w\subseteq[e,w]$
for every $w$.
\end{proposition}

\begin{proof}
We prove the statement assuming right generator positivity,
the proof for left generator positivity is similar.
For each permutation $w$, choose a reduced word $\mathbf w$ and
let $D_{\mathbf w}$ be the corresponding product of the $b_s$'s.
By the subword criterion, the support of $D_{\mathbf w}$ is exactly
$[e,w]$, and $[w]D_{\mathbf w}=1$. By \Uax\ we also have
$[A_w]D_{\mathbf w}=1$. Starting with $A_e=e$ and successively multiplying on the right
by the generators in $\mathbf w$, we see that $D_{\mathbf w}$ is a nonnegative linear
combination of the elements of $\cA$.

Recall that we do not assume the coefficients of the $A_z$'s
in the permutation basis to be nonnegative. Thus, even though
$A_w$ occurs in $D_{\mathbf w}$ and the latter is supported on
$[e,w]$, we cannot yet conclude that $A_w$ is supported on
$[e,w]$: there could be cancellation. To get around this, for each $z$ we construct a linear
functional $f_z$ that takes positive values on permutations
in the upper Bruhat interval $[z,w_0]$ and vanishes on all
other permutations.

For each $z$ let $h=z^{-1}w_0$ and define
\[
 f_z(X)=[w_0](XD_{\mathbf h}).
\]
By right generator positivity, $A_xD_{\mathbf h}$ is a nonnegative
linear combination of the elements of $\cA$. Since by \Uax\
only $A_{w_0}$ contains $w_0$, with coefficient one, we have
\[
 f_z(A_x)=[w_0](A_xD_{\mathbf h})
 =[A_{w_0}](A_xD_{\mathbf h})\geq 0.
\]

On the other hand, for a permutation $u$ we have $f_z(u)>0$
if and only if
\[
 u^{-1}w_0\leq z^{-1}w_0,
\]
or equivalently, $z\leq u$. Moreover, $f_z(z)=1$, so by \Uax\
we have $f_z(A_z)=1$.

Now suppose $A_z$ occurs with a positive coefficient in
$D_{\mathbf w}$. Since all the $A$-coordinates of $D_{\mathbf w}$
are nonnegative, we have $f_z(D_{\mathbf w})>0$. But
$D_{\mathbf w}$ is supported on $[e,w]$, so this is possible
only if $z\leq w$. We conclude that the transition matrix
from the $D_{\mathbf w}$'s to the $A_w$'s is unitriangular
with respect to Bruhat order. Its inverse has the same property.
In particular, $A_w$ is supported on $[e,w]$.
\end{proof}

\begin{lemma}\label{lem:coatom}
For every coatom $u\lessdot w$ in Bruhat order we have $a_{u,w}=1$.
\end{lemma}

\begin{proof}
By the strong exchange property, there is exactly one way to
delete a letter from a reduced word $\mathbf w$ for $w$ to
obtain a reduced word for $u$. Thus $[u]D_{\mathbf w}=1$.
In the expansion of $D_{\mathbf w}$ in the basis $\cA$,
only $A_w$ and $A_u$ can contribute to the coefficient of $u$,
by length triangularity. Since $A_w$ occurs with coefficient
one and $A_u$ with a nonnegative coefficient, we get
$a_{u,w}\leq 1$.

It remains to show that $a_{u,w}\geq 1$. If $u$ and $w$
differ by multiplication by a simple reflection, this follows
from \Cax. Otherwise, write $w$ as the permutation obtained
from $u$ by exchanging the entries in positions $i<j$,
where $j>i+1$. Since $u\lessdot w$, we have $u(i)<u(j)$,
and none of the entries between these two positions lies
strictly between $u(i)$ and $u(j)$.

Since $u(i)<u(j)$, there is at least one ascent of $u$
between positions $i$ and $j$. Note that every such ascent
is also an ascent of $w$. Indeed, away from the two endpoints
nothing changes, and at the endpoints this follows from the
condition on the intermediate entries.

Choose such an ascent $t=s_k$, where $i\leq k<j$.
By the lifting property we have $ut\lessdot wt$.
Moreover, $ut\ne w$. Since $t$ is an ascent of both $u$ and $w$, we have
$\ell(ut)=\ell(w)$ and $\ell(wt)=\ell(w)+1$.
Since $wt>w$, Lemma~\ref{lem:generator} gives
\[
 A_w+A_wt=A_{wt}+
 \sum_{\substack{zt<z\\\ell(z)\leq\ell(w)}}c^t_{z,w}A_z.
\]
We compare the coefficients of $ut$ on both sides.
Since $ut\ne w$ and $\ell(ut)=\ell(w)$, by \Uax\ we have
$[ut]A_w=0$, while $[ut](A_wt)=[u]A_w=a_{u,w}$.
On the right, by length triangularity, only $A_{wt}$
and $A_{ut}$ can contribute to the coefficient of $ut$.
Thus
\[
 a_{u,w}=a_{ut,wt}+c^t_{ut,w}\geq a_{ut,wt}.
\]

We can now repeat the argument with the cover $ut\lessdot wt$.
At each step the length of the upper permutation increases
by one, so eventually we reach a cover to which \Cax\ applies.
It follows that $a_{u,w}\geq 1$, as desired.
\end{proof}

\begin{lemma}\label{lem:strict-length}
The length bound in Lemma~\ref{lem:generator} can be made strict:
if $sw>w$, then
\[
 b_sA_w=A_{sw}+
 \sum_{\substack{sz<z\\\ell(z)<\ell(w)}}c^s_{z,w}A_z,
 \qquad c^s_{z,w}\geq 0.
\]
The analogous statement holds on the right.
\end{lemma}

\begin{proof}
Suppose $sw>w$ and $A_z$ occurs in the sum in
Lemma~\ref{lem:generator} with $\ell(z)=\ell(w)$.
By Proposition~\ref{prop:support} and the lifting property,
$b_sA_w$ is supported on $[e,sw]$. By the same proposition,
the elements $A_x$ with $x\leq sw$ form a basis of the subspace
spanned by the permutations in $[e,sw]$. Since $A_z$ occurs
in $b_sA_w$, we have $z\leq sw$. Together with
$\ell(z)=\ell(sw)-1$, this gives $z\lessdot sw$.

Since both $z$ and $sw$ have left descent $s$, the lifting
property gives $sz\lessdot w$. Moreover, $z\ne w$, since
$w$ does not have left descent $s$. Thus by length triangularity
and Lemma~\ref{lem:coatom} we have
\[
 [z](b_sA_w)=[z]A_w+[sz]A_w=0+1=1.
\]
On the other hand, since $z\lessdot sw$, Lemma~\ref{lem:coatom}
gives $[z]A_{sw}=1$. By length triangularity, among the remaining
basis elements in the expansion of $b_sA_w$ only $A_z$ can
contribute to the coefficient of $z$. Thus
\[
 1=[z](b_sA_w)=1+c^s_{z,w},
\]
and therefore $c^s_{z,w}=0$. The argument on the right is similar.
\end{proof}

\begin{proposition}\label{prop:projector}
Let $J\subseteq\{s_1,\ldots,s_{n-1}\}$, and let $W_J=\langle J\rangle$
be the corresponding parabolic subgroup with longest element $p_J$.
Then
\[
 A_{p_J}=\sum_{g\in W_J}g.
\]
Moreover, multiplication by $A_{p_J}$, on either the left or
the right, has a nonnegative matrix in $\cA$.
\end{proposition}

\begin{proof}
By Proposition~\ref{prop:support}, $A_{p_J}$ is supported on
$[e,p_J]=W_J$. Since every $s\in J$ is a left descent of $p_J$,
Lemma~\ref{lem:generator} gives $sA_{p_J}=A_{p_J}$.
Thus the coefficients of all permutations in $W_J$ are equal.
Since $[p_J]A_{p_J}=1$, they are all equal to one.

Now suppose $J$ is nonempty and put
\[
 T=\frac{1}{|J|}\sum_{s\in J}\frac{b_s}{2}.
\]
With respect to the inner product in which the permutations
form an orthonormal basis, left multiplication by each $b_s/2$
is an orthogonal projection. The average of these projections
has all eigenvalues in $[0,1]$, and its $1$-eigenspace is
the intersection of their fixed subspaces. Since all eigenvalues other than $1$ are strictly less than $1$,
left multiplication by $T^k$ converges, as $k\to\infty$,
to the orthogonal projection onto the $1$-eigenspace,
which is precisely the subspace fixed by $W_J$.
This projection is given by left multiplication by
\[
 \frac{1}{|W_J|}\sum_{g\in W_J}g
 =\frac{1}{|W_J|}A_{p_J}.
\]
By \Gax, left multiplication by $T$ has a nonnegative matrix
in $\cA$, and hence so does left multiplication by $T^k$.
Passing to the limit, we conclude that left multiplication
by $A_{p_J}$ has a nonnegative matrix in $\cA$.
The argument on the right is similar.
For $J=\varnothing$ we have $A_{p_J}=e$, and the statement
is immediate.
\end{proof}

Thus in \Gax\ we could equivalently require positivity of
multiplication by the sums of elements of all standard
parabolic subgroups. 

\begin{example}\label{ex:upper-bound}
Let us return to the example of $w=3412$ from the
introduction. A direct calculation gives
\[
 X=b_2b_1b_3b_2=B_{3412}+B_{1324}.
\]
By \Uax\ and \Gax, the expansion of $X$ in any positive
basis is $A_{3412}$ plus a nonnegative linear combination
of shorter basis elements.

Since $s_2X=Xs_2=X$, Lemma~\ref{lem:generator} implies
that only elements $A_v$ with $s_2$ as both a left and a
right descent can occur in this expansion. The only such
permutations shorter than $3412$ are $1324$, $3214$ and
$1432$. By Proposition~\ref{prop:projector}, the three
corresponding basis elements are sums of elements of
parabolic subgroups. In particular, their coefficients
are nonnegative. Hence
\[
 [e]A_{3412}\leq [e]X=2,\qquad
 [s_2]A_{3412}\leq [s_2]X=2.
\]
Thus the two coefficients we discussed in the introduction
cannot exceed two.
\end{example}

\section{Cells, tableaux and characters}\label{sec:cells}

\subsection{A six-element calculation}

Let $s,t$ be adjacent simple reflections. Denote by $V_s$ and
$V_t$ the subspaces fixed by right multiplication by $s$ and $t$,
respectively, and let $V_{st}=V_s\cap V_t$.
By Lemma~\ref{lem:generator}, $V_s$ has a basis consisting
of the elements $A_w$ with $s\in D_R(w)$, and similarly for
$V_t$. Thus $V_{st}$ has a basis consisting of the elements
$A_w$ with both $s,t\in D_R(w)$.
It follows that a basis of $V_s/V_{st}$ is given by the images
of the elements $A_w$ with $s\in D_R(w)$ and $t\notin D_R(w)$.
Similarly, a basis of $V_t/V_{st}$ is given by the images of
those with $t\in D_R(w)$ and $s\notin D_R(w)$.

\begin{lemma}\label{lem:star-quotients}
Right multiplication by $b_t$ and $b_s$ induces mutually
inverse maps
\begin{equation}\label{eq:star}
 V_s/V_{st}\ \underset{b_s}{\overset{b_t}{\rightleftarrows}}\
 V_t/V_{st}.
\end{equation}
Each map sends every vector of the corresponding quotient
basis to a positive multiple of a single basis vector.
\end{lemma}

\begin{proof}
Since $b_tt=b_t$, right multiplication by $b_t$ maps
$V_s$ into $V_t$. Moreover, it acts on $V_{st}$ as
multiplication by $2$. Thus it induces a map from
$V_s/V_{st}$ to $V_t/V_{st}$. Similarly, right multiplication
by $b_s$ induces a map in the opposite direction.

Let $H=\langle s,t\rangle$ and put
\[
 B_H=\sum_{g\in H}g=e+s+t+st+ts+sts.
\]
The key observation is that
\[
 b_s b_t b_s=b_s+B_H.
\]
Since $Xb_s=2X$ for $X\in V_s$, it follows that
\[
 Xb_t b_s=X+\frac12 XB_H.
\]
Now $XB_H$ belongs to $V_{st}$, since $B_Hs=B_Ht=B_H$.
Thus right multiplication by $b_t$ followed by right
multiplication by $b_s$ induces the identity on $V_s/V_{st}$.
Interchanging $s$ and $t$, we see that the two maps
are inverse to each other.

By \Gax, both maps have nonnegative matrices in the quotient
bases. Since a nonnegative matrix with a nonnegative inverse
has exactly one nonzero entry in each row and each column,
each map sends a basis vector to a positive multiple of
a single basis vector.
\end{proof}

Let $s,t$ be adjacent simple reflections. The \emph{right star domain}
for the pair $\{s,t\}$ consists of the permutations $w$ with exactly
one of $s,t$ in $D_R(w)$. On this domain, the ordinary Knuth move
on the three consecutive positions corresponding to $s,t$
defines an involution $w\mapsto w^*$. Following Kazhdan and Lusztig,
we call this the \emph{right star operation}. The left star domain
and left star operation are defined similarly, using left descents
and Knuth moves on three consecutive values.

\begin{lemma}\label{lem:star}
The map \eqref{eq:star} from $V_s/V_{st}$ to $V_t/V_{st}$
sends the image of $A_w$ to the image of $A_{w^*}$.
The analogous statement holds for the left star operation.
\end{lemma}

\begin{figure}[ht]
\centering
\begin{tikzpicture}[x=1.86cm,y=.98cm, every node/.style={font=\small},
  perm/.style={draw=ink,rounded corners=3pt,fill=white,inner xsep=6pt,inner ysep=2.5pt},
  star/.style={draw=warm,line width=1.1pt,{Stealth[length=3pt,width=4pt]}-{Stealth[length=3pt,width=4pt]}}, lab/.style={midway,sloped,above,fill=white,inner sep=.9pt,text=ink}]
\node[perm] (a) at (0,0) {$1342$};
\node[perm,fill=gold] (b) at (-1,1) {$3142$};
\node[perm] (c) at (1,1) {$1432$};
\node[perm,fill=gold] (d) at (-1,2.2) {$3412$};
\node[perm] (e) at (1,2.2) {$4132$};
\node[perm] (f) at (0,3.2) {$4312$};
\draw[gray] (a)--node[lab] {$s_1$}(b); \draw[gray] (a)--node[lab] {$s_2$}(c);
\draw[gray] (d)--node[lab] {$s_1$}(f); \draw[gray] (e)--node[lab] {$s_2$}(f);
\draw[star] (b)--node[left] {$s_2$}(d);
\draw[star] (c)--node[right] {$s_1$}(e);
\end{tikzpicture}
\caption{The right star operations in the coset $3412\langle s_1,s_2\rangle$. A label $s_i$ means that the two permutations differ by exchanging positions $i$ and $i+1$.}
\label{fig:stars}
\end{figure}
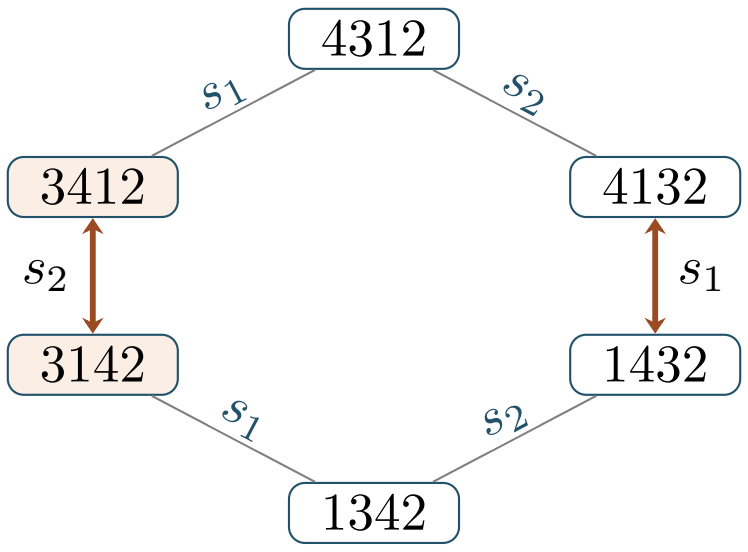

\begin{proof}
In each coset $wH$, where $H=\langle s,t\rangle$, four of the
six permutations belong to the right star domain. They are paired by the Knuth moves
\[
 213\leftrightarrow231,\qquad
 132\leftrightarrow312,
\]
where we record only the relative order of the entries in the
three positions.

Consider first the star move from the shorter permutation $w$
to the longer permutation $w^*$. Interchanging $s$ and $t$ if necessary,
suppose $s\in D_R(w)$ and $t\notin D_R(w)$. Then $w^*=wt$. By Lemma~\ref{lem:generator},
$A_{w^*}$ occurs in $A_wb_t$ with coefficient one.
Since $t\in D_R(w^*)$ and $s\notin D_R(w^*)$, the image
of $A_{w^*}$ in $V_t/V_{st}$ is nonzero.
By Lemma~\ref{lem:star-quotients}, the image of $A_w$
under \eqref{eq:star} is a positive multiple of a single
quotient basis vector. This vector must therefore be
the image of $A_{w^*}$, and the coefficient must be one.

This proves the statement for the star move that increases
length. By Lemma~\ref{lem:star-quotients}, the map induced
by right multiplication by $b_s$ is the inverse of the map
induced by $b_t$. It therefore sends the image of $A_{w^*}$
back to the image of $A_w$, proving the statement for the
star move that decreases length.
The argument for left star operations is similar.
See Figure~\ref{fig:stars}.
\end{proof}

In either $W$-graph, we say that two vertices are joined by a
\emph{simple edge} if there is an arrow in each direction
between them.

\begin{corollary}\label{cor:simple}
The simple edges in $\Gamma_L$ and $\Gamma_R$ are exactly
the left and right star moves, respectively. Every arrow
along a simple edge has weight one. Along any one-way arrow,
the corresponding descent set strictly increases.
\end{corollary}

\begin{proof}
Consider an arrow $w\xrightarrow{s}z$ in $\Gamma_L$.
By Lemma~\ref{lem:generator}, we have $s\notin D_L(w)$
and $s\in D_L(z)$. Suppose there is also a simple reflection
$t\in D_L(w)\setminus D_L(z)$.

First, $s$ and $t$ must be adjacent. Indeed, if they commuted,
then left multiplication by $b_s$ would preserve the subspace
fixed by left multiplication by $t$. Since this subspace has
a basis consisting of the elements $A_x$ with $t\in D_L(x)$,
we would have $t\in D_L(z)$, a contradiction.

We can therefore apply Lemma~\ref{lem:star} to the pair
$\{s,t\}$. Since $w$ has descent $t$ but not $s$, and $z$
has descent $s$ but not $t$, the arrow survives in the
corresponding quotient. Thus $z$ is the star partner of $w$,
the arrow has weight one, and there is an opposite arrow
$z\xrightarrow{t}w$, also of weight one.

Conversely, by Lemma~\ref{lem:star}, every star move gives
arrows in both directions. It follows that the simple edges
are exactly the star moves and that all arrows along them
have weight one. If there is an arrow from $w$ to $z$ but
not from $z$ to $w$, the above argument shows that no left
descent can be lost. Thus $D_L(w)\subsetneq D_L(z)$.

The argument for $\Gamma_R$ is similar.
\end{proof}

\begin{figure}[ht]
\centering
\begin{tikzpicture}[x=2.43cm,y=1.03cm,
p/.style={rounded corners=3pt,draw=ink,minimum width=1.4cm,minimum height=.49cm,font=\normalsize},
edge/.style={{Stealth[length=3pt,width=3.8pt]}-{Stealth[length=3pt,width=3.8pt]},semithick,draw=ink},
every node/.style={font=\small}]
\node at (.5,2.7) {recording tableau $Q$};
\node at (-1.46,.55) [rotate=90] {insertion tableau $P$};
\node at (0,1.9) {$\tinytableau{2}{3}$};
\node at (1,1.9) {$\tinytableau{3}{2}$};
\node at (-.85,1) {$\tinytableau{2}{3}$};
\node at (-.85,0) {$\tinytableau{3}{2}$};
\node[p,fill=gold] (a) at (0,1) {$3412$};
\node[p,fill=gold] (b) at (1,1) {$3142$};
\node[p,fill=pale] (c) at (0,0) {$2413$};
\node[p,fill=pale] (d) at (1,0) {$2143$};
\draw[edge] (a)--(c);
\draw[edge] (b)--(d);
\draw[edge,warm] (a)--(b);
\draw[edge,warm] (c)--(d);
\end{tikzpicture}
\caption{The two-sided cell of shape $(2,2)$. Columns are left cells and rows are right cells. The horizontal star moves carry one left cell onto the other, preserving its left arrows and their weights.}
\label{fig:grid}
\end{figure}
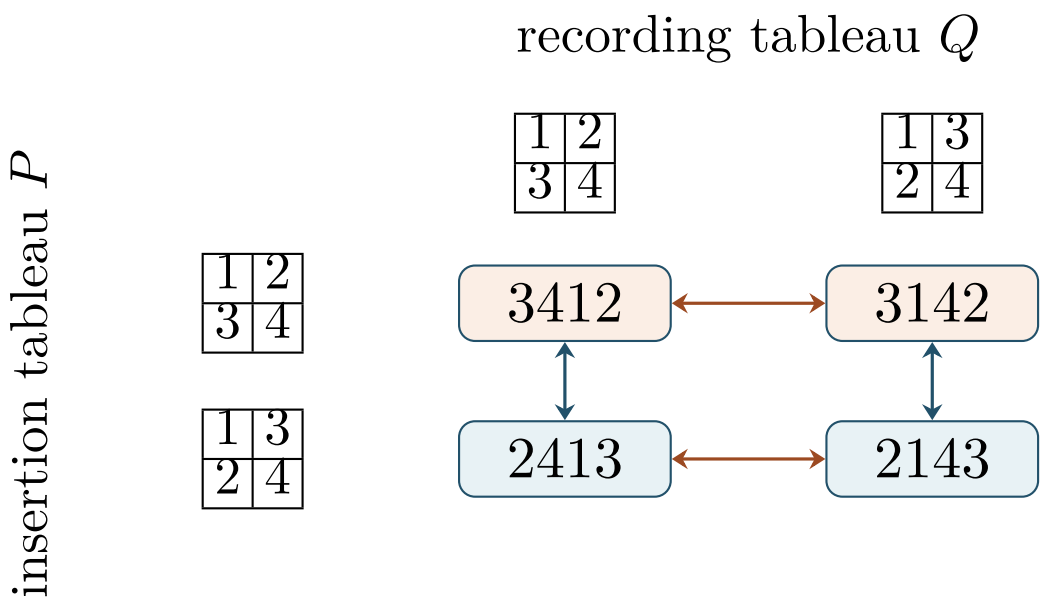

\begin{example}
Consider the coset in Figure~\ref{fig:stars}, with $s=s_1$ and $t=s_2$.
In the KL basis we have
\[
 C_{4132}b_2=C_{4312}+C_{1432}.
\]
The leading term $C_{4312}$ has both right descents, so it vanishes
in $V_t/V_{st}$. The surviving term gives the star move from $4132$
to the shorter permutation $1432$. By Lemma~\ref{lem:star}, the same
quotient map sends $\overline A_{4132}$ to $\overline A_{1432}$ for
every positive basis. Right multiplication by $b_1$ gives the inverse
map. The highlighted pair $3142,3412$ also appears in Figure~\ref{fig:grid}.
\end{example}

\subsection{Robinson--Schensted cells}

Let us recall a few facts about the Robinson--Schensted
correspondence that we will use \cite[Ch.~7]{EC2}; see also
the dual equivalence graphs of \cite{Assaf}.
Right Knuth moves preserve the insertion tableau $P$ and
connect all permutations with the same $P$. The effect of a
Knuth move on positions $i,i+1,i+2$ on the recording tableau
$Q$ is known as an \emph{elementary dual equivalence}.
Such a move is available precisely when exactly one of
$i,i+1$ is a descent of $Q$. It depends only on the positions
of the three entries in the tableau, so it can also be
performed in any initial subtableau containing these entries.
Elementary dual equivalences connect all standard Young
tableaux of a given shape.

Recall also that the right descents of $w$ are precisely
the descents of $Q(w)$, where $i$ is a descent of a tableau
if $i+1$ appears in a lower row than $i$. Inversion of a
permutation interchanges its insertion and recording tableaux.

\begin{lemma}[Tableau separation, Vogan {\cite{Vogan}}]\label{lem:separation}
Let $T$ be a standard Young tableau. For every sequence of
elementary dual equivalences, including the empty sequence,
record whether the sequence can be performed on $T$ and,
if so, the descent set of the resulting tableau.
This information uniquely determines $T$.
\end{lemma}
\begin{proof}
We induct on $n$, the size of the tableau. Suppose two tableaux
$T$ and $T'$ give the same data. Restricting to moves involving
$1,\ldots,n-1$ and descents in $\{1,\ldots,n-2\}$, we see by
induction that $T$ and $T'$ have the same subtableau on
$1,\ldots,n-1$.

Suppose the boxes containing $n$ are different, and let $r<r'$
be their row numbers. Since row $r'$ has an addable box in
the common subtableau, row $r'-1$ has a removable corner.
Choose a sequence of elementary dual equivalences that moves
$n-1$ into this corner. Such a sequence exists because elementary
dual equivalences connect all standard tableaux of a given shape.

Apply the same sequence of moves to both $T$ and $T'$.
The entry $n-1$ is now in row $r'-1$ in both tableaux,
while the positions of $n$ have not changed. Thus $n-1$
is a descent in exactly one of the two resulting tableaux,
contradicting our assumption.
\end{proof}

\begin{example}
Consider the two standard tableaux on the left of the
arrows below. Both have descent set $\{2\}$.
Applying the elementary dual equivalence on $1,2,3$
to each of them, we get
\[
 \begin{array}{@{}ccc@{}}1&2&4\\3&&\end{array}
 \ \longmapsto\
 \begin{array}{@{}ccc@{}}1&3&4\\2&&\end{array}
 \qquad\qquad
 \begin{array}{@{}cc@{}}1&2\\3&4\end{array}
 \ \longmapsto\
 \begin{array}{@{}cc@{}}1&3\\2&4\end{array}.
\]
The resulting tableaux have descent sets $\{1\}$ and
$\{1,3\}$, respectively. Thus, although the original
tableaux have the same descent set, we can distinguish
them by applying an elementary dual equivalence.
\end{example}

\begin{theorem}[Robinson--Schensted cells]\label{thm:cells}
Two permutations belong to the same left cell if and only if
they have the same recording tableau, and to the same right
cell if and only if they have the same insertion tableau.
Moreover, the bijections between left cells given by right
star operations induce isomorphisms of their based cell modules.
\end{theorem}

Our proof follows the general strategy of Ariki's proof
for the KL basis \cite{Ariki}, also used by Jensen for the
$p$-canonical basis \cite{JensenABC}. The point is that
the properties of star operations needed in the proof
follow from our axioms.

\begin{proof}
By Corollary~\ref{cor:simple}, the simple edges in $\Gamma_L$
are exactly the left star moves. By the classical theory of
Knuth moves \cite[Ch.~7]{EC2}, these moves connect precisely
the permutations with the same recording tableau. Thus any
two permutations with the same recording tableau belong to
the same left cell. What remains to show is that the other
arrows do not merge these components into larger cells.

Let $\mathcal L$ be a left cell. By Lemma~\ref{lem:descents},
all permutations in $\mathcal L$ have the same right descent set.
We first show that a right star operation sends $\mathcal L$
bijectively to another left cell, preserving all the arrows
within the cell, including their labels and weights.

Suppose the common right descent set of $\mathcal L$ contains
$s$ but not $t$, where $s,t$ are adjacent simple reflections.
Since left and right multiplication commute, the map
\eqref{eq:star} commutes with left multiplication by every $b_r$.
Denote this map by $\varphi$ and write $\overline A_x$ for
the image of $A_x$ in the corresponding quotient.

Suppose $w\xrightarrow{r}z$ is a left arrow of weight $c$,
with $w,z\in\mathcal L$. Since both $w$ and $z$ have right
descent $s$ but not $t$, the coefficient of $\overline A_z$
in $b_r\overline A_w$ is still $c$.
By Lemma~\ref{lem:star}, we have
$\varphi(\overline A_x)=\overline A_{x^*}$ for every basis
vector of $V_s/V_{st}$. Thus $\varphi$ changes the labels
of the basis vectors but leaves their coefficients unchanged.
Since
\[
 b_r\overline A_{w^*}
 =b_r\varphi(\overline A_w)
 =\varphi(b_r\overline A_w),
\]
the coefficient of $\overline A_{z^*}$ in
$b_r\overline A_{w^*}$ is also $c$. In other words, there is
an arrow $w^*\xrightarrow{r}z^*$ of weight $c$.

Applying this observation to paths in both directions,
we see that all the permutations $w^*$ with $w\in\mathcal L$
belong to a single left cell. Applying the inverse star
operation shows that they form the entire cell.

We can now repeat the argument. Any sequence of right star
operations is defined either for all permutations in
$\mathcal L$ or for none of them. Whenever it is defined,
the resulting permutations belong to the same left cell
and hence have the same right descent set. By
Lemma~\ref{lem:separation}, all permutations in $\mathcal L$
therefore have the same recording tableau. This proves
the assertion about left cells. The argument for right
cells is similar.

Finally, the module associated with a left cell $\mathcal L$
is the span of the basis elements reachable from $\mathcal L$
modulo the span of those reachable from, but not belonging to,
$\mathcal L$. The matrices of the generators in the resulting
basis are obtained by restricting the generator matrices
to the vertices in $\mathcal L$. We have shown that right
star operations preserve the off-diagonal entries of these
matrices. They also preserve the diagonal entries, since
right star operations preserve left descent sets.
This proves the last assertion.
\end{proof}

We will also use star operations to compare different positive
bases. Let $\cA$ and $\cA'$ be two positive bases, and write
\[
 A_w=\sum_v m_{v,w}A'_v.
\]

\begin{lemma}\label{lem:transport}
Suppose $v$ and $w$ belong to the domain of the same left
or right star operation. Then
\begin{equation}\label{eq:transport}
 m_{v^*,w^*}=m_{v,w}.
\end{equation}
\end{lemma}

\begin{proof}
Consider a right star operation for the pair $\{s,t\}$,
and suppose both $v$ and $w$ have right descent $s$ but not $t$.
In the quotient $V_s/V_{st}$ we have
\[
 \overline A_w=
 \sum_{\substack{x:\,s\in D_R(x)\\t\notin D_R(x)}}
 m_{x,w}\overline A'_x.
\]
By Lemma~\ref{lem:star}, applying the map from $V_s/V_{st}$
to $V_t/V_{st}$ in \eqref{eq:star}, given by right
multiplication by $b_t$, we obtain
\[
 \overline A_{w^*}=
 \sum_{\substack{x:\,s\in D_R(x)\\t\notin D_R(x)}}
 m_{x,w}\overline A'_{x^*}.
\]
Comparing the coefficients of $\overline A'_{v^*}$ gives
$m_{v^*,w^*}=m_{v,w}$.

The case when both permutations have descent $t$ but not
$s$ is similar. If they have different descents among
$s,t$, both coefficients in \eqref{eq:transport} are zero
by Lemma~\ref{lem:generator}.
The argument for left star operations is analogous.
\end{proof}

Thus the coefficient $m_{v,w}$ remains unchanged whenever
we apply the same star operation to both $v$ and $w$.
For the $p$-canonical basis and the KL basis, this identity
was proved by Jensen \cite[Corollary~4.7]{JensenABC}.

\subsection{Which Specht module?}

Recall that Gessel's fundamental quasisymmetric function
associated with $S\subseteq[n-1]$ is
\[
 F_S=\sum_{\substack{i_1\leq\cdots\leq i_n\\
                    i_j<i_{j+1}\text{ for }j\in S}}
 x_{i_1}\cdots x_{i_n}.
\]
For a composition $\alpha=(\alpha_1,\ldots,\alpha_k)$ of $n$,
divide $[n]$ into consecutive blocks of sizes
$\alpha_1,\ldots,\alpha_k$. Let $J_\alpha$ consist of the
indices $i$ for which $i$ and $i+1$ belong to the same block,
and let $M_\alpha$ denote the corresponding monomial
quasisymmetric function.

\begin{lemma}\label{lem:frob}
Let $M$ be an $S_n$-module with a basis $(v_x)$ such that
the subspace fixed by each simple reflection is spanned
by a subset of this basis. For each basis vector put
\[
 I(x)=\{i:s_iv_x=v_x\}.
\]
Then the Frobenius characteristic of $M$ is given by
\[
 \ch M=\sum_x F_{[n-1]\setminus I(x)}.
\]
\end{lemma}
\begin{proof}
The coefficient of $M_\alpha$ in $\ch M$ is
$\langle\ch M,h_\alpha\rangle$, by the duality between
the monomial and complete homogeneous symmetric functions.
By Frobenius reciprocity, this is the multiplicity of the
trivial representation in the restriction of $M$ to
$W_{J_\alpha}$, which is $\dim M^{W_{J_\alpha}}$.
Since the subspace fixed by each simple reflection is spanned
by a subset of the basis, the subspace fixed by $W_{J_\alpha}$
has a basis consisting of the vectors $v_x$ with
$J_\alpha\subseteq I(x)$.

On the other hand, $M_\alpha$ occurs in $F_{[n-1]\setminus I(x)}$
with coefficient one if all the required strict rises occur
at block boundaries, and with coefficient zero otherwise.
This is precisely the condition $J_\alpha\subseteq I(x)$.
Thus the coefficients of $M_\alpha$ on the two sides agree
for every composition $\alpha$.
\end{proof}

\begin{theorem}\label{thm:specht}
Let $Q$ be a standard Young tableau of shape $\lambda$.
The corresponding left cell module $M_Q$ is isomorphic
to the Specht module $S^{\lambda^\transpose}$.
\end{theorem}

The transpose appears because of our choice of generators
$b_s=1+s$ rather than $1-s$; see also \cite[\S8]{Haiman}.

\begin{proof}
By Lemma~\ref{lem:generator}, the image of $b_s$ in the
cell module is spanned by the basis elements with left
descent $s$, and $b_s$ acts on each of them by multiplication
by two. Thus the subspace fixed by $s$ is spanned by
precisely these basis elements, and Lemma~\ref{lem:frob}
applies.

By Theorem~\ref{thm:cells}, the insertion tableaux of the
permutations in the cell run over all standard Young tableaux
of shape $\lambda$. Their descent sets are precisely the
left descent sets of the corresponding permutations.
Since transposing a standard tableau complements its descent
set, Lemma~\ref{lem:frob} gives
\[
 \ch M_Q=\sum_{T\in\SYT(\lambda^\transpose)}F_{\Des(T)}
 =s_{\lambda^\transpose},
\]
where the last equality is Gessel's identity \cite{Gessel}.
We conclude that
\begin{equation}\label{eq:specht}
 M_Q\simeq S^{\lambda^\transpose}.
\end{equation}
\end{proof}

\subsection{The order on shapes}

Recall that a partition $\mu$ dominates a partition $\nu$,
written $\mu\unrhd\nu$, if
\[
 \sum_{i=1}^k\mu_i\geq\sum_{i=1}^k\nu_i
\]
for every $k$. For a partition $\nu$, write $p_\nu=p_{J_\nu}$.
This is the permutation obtained by reversing each of the
consecutive blocks of sizes $\nu_1,\nu_2,\ldots$.
Its Robinson--Schensted shape is $\nu^\transpose$, since
inserting each successive decreasing block adds a new column
to the insertion tableau.

Write $x\rightsquigarrow y$ if there is a directed path from
$x$ to $y$ in $\Gamma_L\cup\Gamma_R$, allowing paths of length
zero. Recall that left star moves connect all permutations
with the same recording tableau, while right star moves
connect all permutations with the same insertion tableau.
Thus any two permutations of the same shape are reachable
from each other.

\begin{theorem}\label{thm:ideal}
For any positive basis, we have $x\rightsquigarrow y$ if and
only if $\sh(y)\unlhd\sh(x)$. In particular, the two-sided
cells are precisely the sets of permutations of the same shape.
If two distinct left cells have the same shape, then there is no
directed path in $\Gamma_L$ from one to the other.

The two-sided ideal generated by $A_x$ has a basis consisting
of the elements $A_y$ with $\sh(y)\unlhd\sh(x)$. Under the
standard decomposition
\[
 \mathbb R[S_n]\simeq\bigoplus_{\mu\vdash n}\End(S^\mu),
\]
this ideal is the sum of the components
\[
 \bigoplus_{\mu\unrhd\sh(x)^\transpose}\End(S^\mu).
\]
\end{theorem}

\begin{proof}
Suppose first that $x\rightsquigarrow p_\mu$. We can then find
products $D,D'$ of the generators $b_s$ such that
\[
 X=DA_xD'
\]
is a nonnegative linear combination of the elements of $\cA$,
with a positive coefficient of $A_{p_\mu}$.
By Proposition~\ref{prop:projector}, right multiplication by
$A_{p_\mu}$ has a nonnegative matrix in $\cA$. Moreover,
$A_{p_\mu}^2=|W_{J_\mu}|A_{p_\mu}$. Thus
\[
 [A_{p_\mu}](XA_{p_\mu})>0.
\]
This coefficient is preserved when we pass to the left cell
module containing $p_\mu$, where it becomes a diagonal entry
of the matrix of $X$. By \eqref{eq:specht}, this cell module
is isomorphic to $S^\mu$. Thus $X$, and hence $A_x$, acts
nontrivially on $S^\mu$.

Now consider $x=p_\nu$. The action of $A_{p_\nu}$ on $S^\mu$
is a scalar multiple of the projection onto the subspace
fixed by $W_{J_\nu}$. By Frobenius reciprocity, the dimension of this subspace
is the multiplicity of $S^\mu$ in the representation
induced from the trivial representation of $W_{J_\nu}$.
This multiplicity is the Kostka number
$K_{\mu\nu}$, which is positive if and only if $\mu\unrhd\nu$. It follows from the preceding argument that
the only shapes reachable from $p_\nu$ are the shapes
$\mu^\transpose$ with $\mu\unrhd\nu$.

On the other hand, let $I$ be the span of the basis elements
reachable from $p_\nu$. By the definition of reachability,
$I$ is preserved by multiplication by every $b_s$ on either
side. Since $s=b_s-1$ and the simple reflections generate
$S_n$, it follows that $I$ is a two-sided ideal.

Since by definition $A_{p_\nu}\in I$, the ideal $I$ contains the two-sided
ideal generated by $A_{p_\nu}$. Each full matrix algebra
$\End(S^\mu)$ is simple, so the latter ideal consists of
precisely those components $\End(S^\mu)$ on which $A_{p_\nu}$
acts nontrivially. As we have just seen, these are exactly
the components with $\mu\unrhd\nu$. Thus
\[
 \dim I\geq\sum_{\mu\unrhd\nu}(f^\mu)^2,
 \qquad f^\mu=\dim S^\mu.
\]
By the Robinson--Schensted correspondence,
$\sum_{\mu\unrhd\nu}(f^\mu)^2$ is exactly the number of
permutations whose shapes are dominated by $\nu^\transpose$.
Since only permutations of these shapes are reachable from
$p_\nu$, we have
\[
 \dim I\leq\sum_{\mu\unrhd\nu}(f^\mu)^2.
\]
Together with the opposite inequality above,
this gives equality. Thus $I$ coincides with the two-sided
ideal generated by $A_{p_\nu}$, and every permutation
whose shape is dominated by $\nu^\transpose$ is reachable
from $p_\nu$.

For an arbitrary permutation $x$ of shape $\nu^\transpose$,
recall that $x$ and $p_\nu$ are reachable from each other.
Thus they reach exactly the same permutations. In particular,
$A_x$ belongs to the ideal we have just described. Moreover,
by the first paragraph of the proof, $A_x$ acts nontrivially
on every $S^\mu$ with $\mu\unrhd\nu$. Hence $A_x$ generates
the entire ideal.

Finally, we show that distinct left cells of the same shape
are incomparable. Work in the quotient of $I$ by the ideal
spanned by the $A_y$ with $\sh(y)\lhd\nu^\transpose$.
By what we have just proved, this quotient is $\End(S^\nu)$,
with basis given by the images $\overline A_y$ of shape
$\nu^\transpose$.

Put $e_\nu=A_{p_\nu}/|W_{J_\nu}|$. Since $K_{\nu\nu}=1$,
the element $e_\nu$ acts on $S^\nu$ as a rank-one projection.
Thus $e_\nu D e_\nu$ is a scalar multiple of $e_\nu$ in
$\End(S^\nu)$ for every $D\in\R[S_n]$.

Suppose a left cell $\mathcal L$ reaches a distinct left
cell $\mathcal L'$ of the same shape. Choose $u\in\mathcal L$
and $v\in\mathcal L'$ with insertion tableau $P(p_\nu)$.
Then $D_L(u)=D_L(v)=J_\nu$, so by
Lemma~\ref{lem:generator} both $\overline A_u$ and
$\overline A_v$ are fixed by $e_\nu$.

Since $v$ is reachable from $u$, there is a product $D$
of the generators $b_s$ with
$[\overline A_v](D\overline A_u)>0$.
By Proposition~\ref{prop:projector}, multiplication by
$e_\nu$ is nonnegative. Since $e_\nu$ fixes $\overline A_u$, we have
$e_\nu D e_\nu\overline A_u=e_\nu D\overline A_u$.
The expansion of $D\overline A_u$ has nonnegative
coefficients, including a positive coefficient at
$\overline A_v$. Since $e_\nu$ fixes $\overline A_v$
and its matrix is nonnegative, this coefficient
cannot decrease upon multiplication by $e_\nu$. Thus
\[
 [\overline A_v](e_\nu D e_\nu\overline A_u)
 \geq [\overline A_v](D\overline A_u)>0.
\]
But $e_\nu D e_\nu$ is a scalar multiple of $e_\nu$,
so $e_\nu D e_\nu\overline A_u$ is a multiple of
$\overline A_u$, a contradiction.
\end{proof}

\section{Recognizing the Kazhdan--Lusztig basis}\label{sec:parity}

We have seen that all positive bases have the same cells.
We now give several simple conditions, each of which
singles out the KL basis among positive bases.
We begin with a condition on the parity of the arrows
in the two $W$-graphs.

\begin{theorem}[Parity criterion]\label{thm:parity}
A positive basis $\cA$ is the KL basis if and only if both
its left and right $W$-graphs are bipartite.
\end{theorem}

Here we mean bipartiteness of the underlying undirected graphs.
Since each graph contains all the edges of the corresponding
weak order, it is connected, and its only possible bipartition
is into permutations of even and odd length. Thus the condition
of the theorem is equivalent to requiring that every arrow
change length parity, as in Figure~\ref{fig:s3}.

We first show that there is at most one positive basis satisfying
the parity condition, and then identify it with the KL basis.
The main idea of the proof is to reintroduce the quantum
parameter. We show that the parity condition allows us
to lift the left and right actions of the group algebra
to actions of the Hecke algebra.

Write the matrix of left multiplication by $b_s$ as $2D_s+N_s$,
where $D_s$ is the diagonal matrix with entry one at $w$ if
$s\in D_L(w)$ and zero otherwise, and $N_s$ has zero diagonal.
Similarly, write the matrix of right multiplication by $b_t$
as $2E_t+M_t$. Introduce a variable $d$ and put
\[
 L_s(d)=dD_s+N_s,\qquad R_t(d)=dE_t+M_t.
\]
The following lemma shows that replacing $2$ by $d$ preserves
commutativity of the left and right actions.

\begin{lemma}\label{lem:commuting}
For a positive basis satisfying the parity condition, we have
\[
 L_s(d)R_t(d)=R_t(d)L_s(d)
\]
for all simple reflections $s,t$.
\end{lemma}

\begin{proof}
Since $D_s$ and $E_t$ are diagonal, we have
\[
 [L_s(d),R_t(d)]
 =d([D_s,M_t]+[N_s,E_t])+[N_s,M_t].
\]
By our parity assumption, the nonzero entries of $N_s$ and $M_t$
connect permutations of opposite length parity. Thus the nonzero
entries of the coefficient of $d$ connect permutations of opposite
length parity, while those of the constant term connect permutations
of the same length parity. In particular, the two matrices have
disjoint supports.

At $d=2$ the commutator vanishes, since left and right multiplication
commute. Since the two matrices have disjoint supports, they must
both be zero. Thus the commutator vanishes for every $d$.
\end{proof}

We next show that the matrices $L_s(d)$ and $R_t(d)$ obtained
from different positive bases are related by a polynomial
change of basis.

\begin{lemma}\label{lem:polynomial-transition}
Let $\cA$ and $\cA'$ be two positive bases satisfying the
parity condition, with corresponding matrices $L_s(d),R_t(d)$
and $L'_s(d),R'_t(d)$. There is a length-unitriangular matrix
$T(d)$ over $\R[d]$ such that
\[
 T(d)L_s(d)=L'_s(d)T(d),\qquad
 T(d)R_t(d)=R'_t(d)T(d).
\]
At $d=2$, the matrix $T(d)$ is the transition matrix from
$\cA$ to $\cA'$.
\end{lemma}

\begin{proof}
Write $e_w$ for the coordinate vector indexed by $w$. So the vector $e_w$ represents $A_w$ for the unprimed
action and $A'_w$ for the primed action. For a word
$\mathbf i=r_1\cdots r_k$ in the simple reflections, put
\[
 v_{\mathbf i}=L_{r_1}\cdots L_{r_k}e_e,
\]
and define $v'_{\mathbf i}$ similarly using the primed matrices.
Since $R_t$ commutes with every $L_s$ and $R_te_e=L_te_e=e_t$,
we have
\[
 L_s v_{\mathbf i}=v_{s\mathbf i},\qquad
 R_t v_{\mathbf i}=v_{\mathbf i t}.
\]
In other words, the left and right generators add a letter
at the beginning and at the end of the word, respectively.

Choose a reduced word $\mathbf w$ for each $w\in S_n$.
The vectors $v_{\mathbf w}$ form a length-unitriangular basis
over $\R[d]$, since each has leading term $e_w$ with coefficient
one. The same is true of the vectors $v'_{\mathbf w}$.
Define $T(d)$ by
\[
 T(d)v_{\mathbf w}=v'_{\mathbf w}.
\]
We claim that $T(d)v_{\mathbf i}=v'_{\mathbf i}$ for every
word $\mathbf i$, not necessarily reduced.

To prove this, we show that the same relations hold among
the generators in both bases. By Lemma~\ref{lem:generator}, the image of $L_s$ lies in
the span of the vectors $e_w$ with $s\in D_L(w)$, and $L_s$
acts on this span by multiplication by $d$. Therefore $L_s^2=dL_s$. We also claim that
\begin{align*}
 L_sL_t&=L_tL_s &&\text{if }st=ts,\\
 L_sL_tL_s-L_s&=L_tL_sL_t-L_t
 &&\text{if }m_{st}=3.
\end{align*}
It suffices to check these relations on $e_e$. Indeed, every
$v_{\mathbf w}$ can be obtained from $e_e$ by applying right
generators, which commute with all the left generators.

Recall that at a left ascent the action of $L_s(d)$
is independent of $d$. By Lemma~\ref{lem:strict-length},
for distinct simple reflections $s,t$ we have
\[
 L_se_e=e_s,\qquad L_sL_te_e=e_{st}.
\]
Indeed, in both cases there is no room for a lower term
with left descent $s$.

If $s,t$ are adjacent, then
$L_sL_tL_se_e=L_se_{ts}$, which is independent of $d$
since $s$ is a left ascent of $ts$. Similarly,
$L_tL_sL_te_e$ is independent of $d$.
Thus both the commuting and cubic relations on $e_e$
are independent of $d$. Since they hold at $d=2$,
they hold for arbitrary $d$.
The same argument applies to the primed matrices.

Now recall the Coxeter word property. If $\mathbf i$ is reduced,
a sequence of braid moves takes it to the chosen reduced word
for the same permutation. If $\mathbf i$ is not reduced,
a sequence of braid moves brings it to a word containing
a square. In our relations a braid move introduces only
correction terms of smaller length, while a square is replaced
by a single letter with coefficient $d$.

Thus, by induction on word length, we can express
$v_{\mathbf i}$ as a linear combination of the chosen
$v_{\mathbf w}$'s. Since the same relations hold for the
primed matrices, the same sequence of reductions expresses
$v'_{\mathbf i}$ in terms of the $v'_{\mathbf w}$'s
with exactly the same coefficients. This proves our claim.

For every chosen reduced word $\mathbf w$, we now have
\[
 T(d)L_sv_{\mathbf w}
 =T(d)v_{s\mathbf w}
 =v'_{s\mathbf w}
 =L'_sv'_{\mathbf w}
 =L'_sT(d)v_{\mathbf w},
\]
and similarly,
\[
 T(d)R_tv_{\mathbf w}
 =T(d)v_{\mathbf w t}
 =v'_{\mathbf w t}
 =R'_tv'_{\mathbf w}
 =R'_tT(d)v_{\mathbf w}.
\]
Since the vectors $v_{\mathbf w}$ form a basis, we obtain
\[
 T(d)L_s=L'_sT(d),\qquad T(d)R_t=R'_tT(d),
\]
as desired.

Finally, at $d=2$ the vectors $v_{\mathbf w}$ and
$v'_{\mathbf w}$ are the coordinates of the same group algebra
element in $\cA$ and $\cA'$, respectively. Thus $T(2)$ is the
ordinary transition matrix from $\cA$ to $\cA'$.
\end{proof}

Recall that by Lemma~\ref{lem:transport}, the entries of
the transition matrix between two positive bases are unchanged
under simultaneous star operations on their indices.
We now establish the analogous property for $T(d)$.

\begin{lemma}\label{lem:polynomial-transport}
Let $T(d)$ be the matrix given by
Lemma~\ref{lem:polynomial-transition}. If $v$ and $w$
belong to the domain of the same left or right star
operation, then
\[
 T_{v^*,w^*}(d)=T_{v,w}(d).
\]
\end{lemma}

\begin{proof}
Consider a right star operation for the pair $\{s,t\}$.
Let $V_s$ denote the span of the vectors $e_w$ with
$s\in D_R(w)$, and put $V_{st}=V_s\cap V_t$.
For $d\ne0$, the image of $R_s(d)$ is precisely $V_s$,
since $R_s(d)$ maps into $V_s$ and acts on it by
multiplication by $d$. The same is true of $R'_s(d)$.
Since $T(d)R_s(d)=R'_s(d)T(d)$ and $T(d)$ is invertible,
we have
\[
 T(d)(V_s)=\operatorname{im}(T(d)R_s(d))
 =\operatorname{im}R'_s(d)=V_s.
\]
Thus $T(d)$ preserves each $V_s$, and hence also $V_{st}$.

The map from $V_s/V_{st}$ to $V_t/V_{st}$ induced by
$R_t(d)$ is independent of $d$, since the basis vectors
of $V_s/V_{st}$ correspond to permutations without right
descent $t$. By Lemma~\ref{lem:star}, this map sends
$\overline e_x$ to $\overline e_{x^*}$.
The same holds for the map induced by $R'_t(d)$.

Suppose both $v$ and $w$ have right descent $s$ but not $t$.
In $V_s/V_{st}$ we have
\[
 T(d)\overline e_w=
 \sum_{\substack{s\in D_R(x)\\t\notin D_R(x)}}
 T_{x,w}(d)\overline e_x,
\]
where the coordinates on the left before applying $T(d)$
are in the unprimed basis, and those on the right are in
the primed basis. Since $T(d)R_t(d)=R'_t(d)T(d)$,
applying the star maps gives the following equality
in $V_t/V_{st}$:
\[
 T(d)\overline e_{w^*}=
 \sum_{\substack{s\in D_R(x)\\t\notin D_R(x)}}
 T_{x,w}(d)\overline e_{x^*}.
\]
Comparing the coefficients of $\overline e_{v^*}$, we obtain
\[
 T_{v^*,w^*}(d)=T_{v,w}(d).
\]

If both $v$ and $w$ have right descent $t$ but not $s$,
the argument is similar. If they have different descents
among $s,t$, both entries are zero since $T(d)$ preserves
$V_s$ and $V_t$.

Since the identity holds for every $d\ne0$, it holds
identically in $d$. The argument for left star operations
is similar.
\end{proof}

\begin{proof}[Proof of Theorem~\ref{thm:parity}]
The KL basis is positive, and the classical generator formula
on either side shows that every arrow changes length parity
\cite{KL}. Let $\cA$ be a positive basis satisfying the parity
condition, and let $T(d)$ be the transition matrix over $\R[d]$
from $\cA$ to the KL basis given by
Lemma~\ref{lem:polynomial-transition}.

Suppose $T(d)\ne I$, and choose a nonzero off-diagonal entry
$T_{v,w}(d)$ of maximal degree $k$. Since the diagonal entries
of $T(d)$ are all one, every entry has degree at most $k$.
Substituting $L_s(d)=dD_s+N_s$ and $L'_s(d)=dD_s+N'_s$
into the intertwining relation $T(d)L_s(d)=L'_s(d)T(d)$
and rearranging, we obtain
\[
 d(D_sT(d)-T(d)D_s)=T(d)N_s-N'_sT(d).
\]
Since $D_s$ is diagonal, taking the $(v,w)$-entry gives
\[
 d\bigl((D_s)_{v,v}-(D_s)_{w,w}\bigr)T_{v,w}(d)
 =\bigl(T(d)N_s-N'_sT(d)\bigr)_{v,w}.
\]
The right-hand side has degree at most $k$, while the
left-hand side is either zero or has degree $k+1$.
Thus the left-hand side must be zero, giving
$(D_s)_{v,v}=(D_s)_{w,w}$. Since this holds for every
simple reflection $s$, we have $D_L(v)=D_L(w)$.
The same argument on the right gives $D_R(v)=D_R(w)$.

Since $v$ and $w$ have the same left and right descent sets,
any star operation defined at one is also defined at the other.
By Lemma~\ref{lem:polynomial-transport}, we have
\[
 T_{v^*,w^*}(d)=T_{v,w}(d).
\]
In particular, this entry is again nonzero and has degree $k$,
so the same argument shows that $v^*$ and $w^*$ have identical
left and right descent sets.

Repeating this argument, we see that any sequence of right
star operations is defined either for both $v,w$ or for neither,
and whenever it is defined, the resulting permutations have
the same right descent set. By Lemma~\ref{lem:separation},
we have $Q(v)=Q(w)$. Similarly, using left star operations,
we get $P(v)=P(w)$. Hence $v=w$, contradicting our choice
of an off-diagonal entry.

Thus $T(d)=I$. Setting $d=2$, we conclude that $\cA$ is
the KL basis.
\end{proof}

There is another way to recognize the KL basis by comparing
the left and right $W$-graphs. Recall that for the KL basis
the arrow weights in both graphs come from the same function
$\mu$ on pairs of permutations \cite{KL}. An arrow from $w$
to $z$ labelled by $s$ is possible only if $z$ has descent $s$
and $w$ does not, on the corresponding side. It turns out
that requiring the weights to agree whenever the descent
sets allow for both a left and a right arrow from $w$ to $z$
already singles out the KL basis among positive bases.

For $z\ne w$, let $L^s_{z,w}$ and $R^t_{z,w}$ denote the
weights of the arrows $w\xrightarrow{s}z$ in $\Gamma_L$
and $w\xrightarrow{t}z$ in $\Gamma_R$, respectively.
We set the weight of a missing arrow to zero.

\begin{corollary}\label{cor:weights}
A positive basis is the KL basis if and only if
\[
 L^s_{z,w}=R^t_{z,w}
\]
whenever
\[
 s\in D_L(z)\setminus D_L(w),\qquad
 t\in D_R(z)\setminus D_R(w).
\]
\end{corollary}

\begin{proof}
Even without the parity assumption, the commutator has
degree at most one in $d$, so we can write
\[
 [L_s(d),R_t(d)]=dX+Y,
\]
where $X$ and $Y$ are independent of $d$. Since the
commutator vanishes at $d=2$, we have $Y=-2X$, and hence
\[
 [L_s(d),R_t(d)]=(d-2)X.
\]
Thus the left and right actions commute for every $d$
if and only if $X=0$.

Expanding the commutator and using the fact that $D_s$ and
$E_t$ commute, we obtain
\[
 X=[D_s,M_t]+[N_s,E_t],\qquad Y=[N_s,M_t].
\]
Since the off-diagonal entries of $N_s$ and $M_t$ are the
arrow weights $L^s_{z,w}$ and $R^t_{z,w}$, respectively,
we have
\[
 X_{z,w}=
 \bigl((D_s)_{z,z}-(D_s)_{w,w}\bigr)R^t_{z,w}
 -\bigl((E_t)_{z,z}-(E_t)_{w,w}\bigr)L^s_{z,w}.
\]

Suppose there is a right arrow $w\xrightarrow{t}z$.
By Lemma~\ref{lem:generator}, $z$ has right descent $t$
and $w$ does not. Moreover, by Lemma~\ref{lem:descents},
we have $D_L(w)\subseteq D_L(z)$. Thus the first term
in the expression for $X_{z,w}$ can be nonzero only if
$s\in D_L(z)\setminus D_L(w)$. The analogous argument
applies to the second term.

If both descent conditions in the corollary hold, we get
$X_{z,w}=R^t_{z,w}-L^s_{z,w}$. Otherwise, both terms are
zero. Thus the weight equalities in the corollary are
equivalent to $X=0$ for every choice of $s,t$, or equivalently,
to the commutation relations
\[
 L_s(d)R_t(d)=R_t(d)L_s(d)
\]
for all $s,t$ and all $d$.

In the proof of Theorem~\ref{thm:parity}, we used the parity
condition only to establish these commutation relations.
The rest of the proof applies without change, so $\cA$
must be the KL basis.

Conversely, the KL basis satisfies the parity condition,
so by Lemma~\ref{lem:commuting} the commutation relations
hold for every $d$. Thus $X=0$, giving the required
weight equalities.
\end{proof}

Given a basis $\cA$, we define its \emph{inversion dual}
$\cA^\vee$ by
\[
 A^\vee_w=\sum_{u\in S_n}(-1)^{\ell(u)+\ell(w)}
 [A_{w_0w}](w_0u)\,u.
\]
In other words, the coefficients of the dual basis are
obtained from the expansions of permutations in the
original basis, with the indices reversed by $w_0$
and appropriate signs.

In matrix form, identify $\cA$ with the matrix $A$ whose
columns are the coordinates of the $A_w$ in the permutation
basis. For a matrix $M$ indexed by $S_n$, put
\[
 (M^\dagger)_{x,y}
 =(-1)^{\ell(x)+\ell(y)}M_{w_0y,w_0x}.
\]
This operation is an anti-involution, and the matrix of
the inversion dual is
\[
 A^\vee=\Phi(A)=(A^{-1})^\dagger=(A^\dagger)^{-1}.
\]

The classical inversion formula for KL polynomials
\cite[Theorem~3.1]{KL} says precisely that the KL basis
is its own inversion dual.

\begin{corollary}[Inversion duality]\label{cor:inversion}
The KL basis is the unique positive basis whose inversion
dual is also positive.
\end{corollary}

\begin{proof}
First note that inversion duality preserves \Uax\ and \Cax.
Indeed, by definition,
\[
 (A^\vee)_{u,w}
 =(-1)^{\ell(u)+\ell(w)}(A^{-1})_{w_0w,w_0u}.
\]
Since $\ell(w_0x)=\ell(w_0)-\ell(x)$, we have
\[
 \ell(w_0u)-\ell(w_0w)=\ell(w)-\ell(u).
\]
Thus length-unitriangularity of $A^{-1}$ implies
length-unitriangularity of $A^\vee$.

Now suppose $\ell(w)-\ell(u)=1$. At such entries,
matrix inversion simply changes the sign, so
\[
 (A^\vee)_{u,w}
 =-(A^{-1})_{w_0w,w_0u}
 =A_{w_0w,w_0u}.
\]
Moreover, if $u=sw$ or $u=ws$ for a simple reflection $s$,
then
\[
 w_0w=(w_0sw_0)(w_0u)
 \quad\text{or}\quad
 w_0w=(w_0u)s,
\]
respectively. Thus \Cax\ for $\cA$ implies
$(A^\vee)_{u,w}\geq 1$, proving \Cax\ for $\cA^\vee$.

Let $B_s$ be the matrix of left multiplication by $b_s$
in the permutation basis. The map $w\mapsto w_0w$
interchanges left multiplication by $s$ and by
$s'=w_0sw_0$. Since multiplication by $s$ changes length
parity, we have
\[
 B_s^\dagger=2I-B_{s'}.
\]
The same identity holds for right multiplication, with
$s'=s$.

Write $M_s(A)=A^{-1}B_sA$ for the matrix of multiplication
by $b_s$ in the basis $\cA$. Using the fact that $\dagger$
is an anti-involution, we obtain
\[
\begin{aligned}
 M_s(A)^\dagger
 &=A^\dagger B_s^\dagger(A^\dagger)^{-1}\\
 &=(A^\vee)^{-1}(2I-B_{s'})A^\vee\\
 &=2I-M_{s'}(A^\vee).
\end{aligned}
\]
Thus
\[
 M_{s'}(A^\vee)=2I-M_s(A)^\dagger.
\]

By Lemma~\ref{lem:generator}, the diagonal entries of
$M_s(A)$ are zero or two, and the above formula simply
interchanges these two values. For the off-diagonal
entries, the formula gives
\[
 (M_{s'}(A^\vee))_{x,y}
 =(-1)^{\ell(x)+\ell(y)+1}(M_s(A))_{w_0y,w_0x}.
\]
Thus entries connecting permutations of opposite length
parity retain their sign, while those connecting
permutations of the same length parity change their sign.

Since $\cA$ is positive, it follows that $\cA^\vee$ is
positive if and only if every arrow in both $W$-graphs
of $\cA$ changes length parity. By
Theorem~\ref{thm:parity}, this happens precisely when
$\cA$ is the KL basis.
\end{proof}

\section{Positive bases in small rank}\label{sec:small}

Let $\cA$ be a positive basis and write
\begin{equation}\label{eq:change}
 A_w=C_w+\sum_{v\ne w}X_{v,w}C_v.
\end{equation}
The results of the previous sections impose quite strong
restrictions on which coefficients $X_{v,w}$ can be nonzero.
By Proposition~\ref{prop:support}, we must have $v<w$ in
Bruhat order. By Lemma~\ref{lem:generator}, if $s\in D_L(w)$, then
$A_w$ belongs to the subspace fixed by left multiplication
by $s$. By the same lemma, this subspace has a basis
consisting of the elements $C_v$ with $s\in D_L(v)$.
Thus $X_{v,w}$ can be nonzero only if $s\in D_L(v)$
for every $s\in D_L(w)$. Together with a similar argument on the right we get 
\[
 D_L(v)\supseteq D_L(w),\qquad D_R(v)\supseteq D_R(w).
\]
By Theorem~\ref{thm:ideal}, applied to both $\cA$ and the
KL basis, the two-sided ideal generated by $A_w$ has a
basis consisting of the elements $C_v$ with
$\sh(v)\unlhd\sh(w)$. Since $A_w$ belongs to this ideal,
we must have $\sh(v)\unlhd\sh(w)$ whenever $X_{v,w}\ne0$.
If $v\lessdot w$, then Lemma~\ref{lem:coatom}, applied to
both bases, gives $[v]A_w=[v]C_w=1$. By length triangularity,
comparing the coefficients of $v$ in \eqref{eq:change}
gives $1=1+X_{v,w}$, so $X_{v,w}=0$. Thus a nonzero
coefficient $X_{v,w}$ requires $\ell(v)\leq\ell(w)-2$.

\begin{example}\label{ex:3412}
Let us return once more to $w=3412$. In
Example~\ref{ex:upper-bound} we obtained an upper bound
on the coefficients of $e$ and $s_2$. We can now explain
why the entire basis element is forced.

We have $\ell(w)=4$ and $D_L(w)=D_R(w)=\{s_2\}$.
Thus any correction term $C_v$ must satisfy $\ell(v)\leq 2$
and have $s_2$ as both a left and a right descent.
The only such permutation is $v=1324$. However,
$\sh(1324)=(3,1)$ is not dominated by $\sh(3412)=(2,2)$.
Hence there are no possible corrections, and we have
$A_{3412}=C_{3412}$ in every positive basis of $\R[S_4]$.
In particular, by \eqref{eq:good}, the coefficients of
both $e$ and $s_2$ are exactly two.
\end{example}

We can restrict the possible coefficients even further
using star operations. By \eqref{eq:transport}, applying
the same left or right star operation to both $v$ and $w$
does not change $X_{v,w}$. Thus, if a sequence of such
operations takes $(v,w)$ to a pair that violates any of
the above conditions, then $X_{v,w}=0$.

\begin{example}\label{ex:24513}
Consider the pair $(v,w)=(21435,24513)$ in $S_5$.
Both permutations have shape $(3,2)$, their lengths differ
by three, and all the above conditions are satisfied.
However, applying the right star operation on positions
$2,3,4$ gives
\[
 (21435,24513)\longmapsto(24135,24153).
\]
Now $24153$ has right descent $s_4$, while $24135$ does not.
Thus $X_{24135,24153}=0$, and by \eqref{eq:transport}
we also have $X_{21435,24513}=0$.
\end{example}

We call a move on a pair of permutations $(v,w)$ a
\emph{simultaneous star move} if it applies the same left
or right star operation to both permutations. In other
words, we perform Knuth moves on the same three consecutive
positions, or dual Knuth moves on the same three consecutive
values. The chosen move must be defined for both permutations.
The equivalence classes of pairs under these moves are called
\emph{simultaneous star orbits}. By Lemma~\ref{lem:transport},
the coefficient $X_{v,w}$ is constant on each such orbit.

\begin{example}\label{ex:orbit-square}
Consider the pair $(14327658,46718235)$ in $S_8$.
We can apply a right star operation on positions $3,4,5$
or a left star operation on values $3,4,5$. Applying both
operations in either order gives the same result:
\[
\begin{array}{ccc}
(14327658,46718235)
 &\xrightarrow{\text{right}}&
(14372658,46781235)\\[6pt]
\big\downarrow\rlap{$\;\scriptstyle\text{left}$}
 &&
\big\downarrow\rlap{$\;\scriptstyle\text{left}$}\\[6pt]
(15327648,56718234)
 &\xrightarrow{\text{right}}&
(15372648,56781234).
\end{array}
\]
These four pairs form the entire simultaneous star orbit.
Thus the four corresponding coefficients $X_{v,w}$
must be equal.
\end{example}

We will see in Corollary~\ref{cor:singular-corrections} that if
$X_{v,w}\ne0$, then $w$ contains both $2341$ and $4123$, and
$P_{v,w}(1)>1$. This applies to every pair in the simultaneous star orbit.

Table~\ref{tab:orbits} lists nine simultaneous star orbits
in $S_8$ that will appear in our classification.
Star operations preserve shape, so the shapes listed for each
representative apply to every pair in its orbit.

\begin{table}[ht]
\centering\small
\begin{tabular}{crrccr}
\toprule
$i$ & $v$ & $w$ & $\sh(v)$ & $\sh(w)$ & $|\mathcal O_i|$\\
\midrule
1 & 14327658 & 46718235 & $(4,2,2)$ & $(4,4)$ & 4\\
2 & 21654387 & 56781234 & $(3,3,1,1)$ & $(4,4)$ & 1\\
3 & 21654387 & 62845173 & $(3,3,1,1)$ & $(4,2,2)$ & 16\\
4 & 15432876 & 48561723 & $(3,2,2,1)$ & $(4,3,1)$ & 4\\
5 & 15432876 & 57813462 & $(3,2,2,1)$ & $(4,3,1)$ & 4\\
6 & 32176548 & 67283415 & $(3,2,2,1)$ & $(4,3,1)$ & 4\\
7 & 32176548 & 73568124 & $(3,2,2,1)$ & $(4,3,1)$ & 4\\
8 & 43218765 & 78345612 & $(2,2,2,2)$ & $(4,2,2)$ & 1\\
9 & 43218765 & 84627351 & $(2,2,2,2)$ & $(3,3,1,1)$ & 4\\
\bottomrule
\end{tabular}
\caption{Representatives and sizes of the nine simultaneous
star orbits $\mathcal O_1,\ldots,\mathcal O_9$.}
\label{tab:orbits}
\end{table}

Together, these nine orbits contain $42$ pairs, involving
$38$ distinct permutations $v$ and $38$ distinct
permutations $w$. For each $i$ and $w$, there is at most
one $v$ such that $(v,w)\in\mathcal O_i$.

\begin{theorem}[Classification through $S_8$]\label{thm:cube}
For $n\leq 7$, the KL basis is the unique positive basis.
In $S_8$, the positive bases are parametrized by the
nine-dimensional cube $[0,1]^9$. They are given by
\[
 A_w(\mathbf t)=C_w+
 \sum_{i=1}^9 t_i\sum_{\{v:(v,w)\in\mathcal O_i\}}C_v,
 \qquad 0\leq t_i\leq 1,
\]
where the orbits $\mathcal O_i$ are given in
Table~\ref{tab:orbits}.

Every positive basis in this cube is fully positive,
and the integral bases are precisely its $512$ vertices.
Moreover, replacing the KL elements by their graded
versions in the above formula gives bases of the Hecke
algebra whose structure constants are Laurent polynomials
with nonnegative coefficients.
\end{theorem}

Of the $8!=40320$ basis elements, only $38$ depend on
the parameters: $34$ depend on one parameter each, and
the remaining four depend on two parameters each.

\begin{example}\label{ex:two-parameters}
Take $w=56781234$. Only $\mathcal O_1$ and $\mathcal O_2$
contribute to $A_w$. The square in Example~\ref{ex:orbit-square} gives the pair in
$\mathcal O_1$, and Table~\ref{tab:orbits} gives the pair
in $\mathcal O_2$. Thus
\[
 A_{56781234}(\mathbf t)
 =C_{56781234}
 +t_1C_{15372648}
 +t_2C_{21654387}.
\]
In particular, two of the nine parameters can vary
independently in this basis element.
\end{example}

Setting all nine parameters to zero gives the KL basis,
while setting them all to one gives the $2$-canonical
basis computed by Jensen and Williamson \cite[\S5.6]{JW}.

\begin{proof}
By Lemma~\ref{lem:transport}, the correction coefficients
are constant on simultaneous star orbits. The computations
in Appendix~\ref{subsec:generator-check} show that generator
positivity forces all these coefficients to be zero for
$n\leq 7$. For $n=8$, only the nine orbits in
Table~\ref{tab:orbits} remain.

After setting the other coefficients to zero, the only
entries of the generator matrices that depend on the
parameters are of the form
\[
 1-t_i,\qquad 2t_i,\qquad 1+t_i.
\]
The first two forms occur for every $i$, so generator
positivity is equivalent to $0\leq t_i\leq 1$ for all $i$.
Since each correction term $C_v$ in $A_w$ satisfies
$\ell(v)\leq\ell(w)-2$, conditions \Uax\ and \Cax\ hold
for every point of the cube. Moreover, since the KL basis
is integral and unitriangular, the basis $A_w(\mathbf t)$
is integral if and only if all nine parameters are integers.

Finally, in Appendix~\ref{subsec:graded-check} we establish
positivity of the structure constants in the Hecke algebra
by comparing them with those of the KL basis and the
$2$-canonical basis. Specializing at $q=1$, we conclude
that every positive basis in $S_8$ is fully positive.
\end{proof}

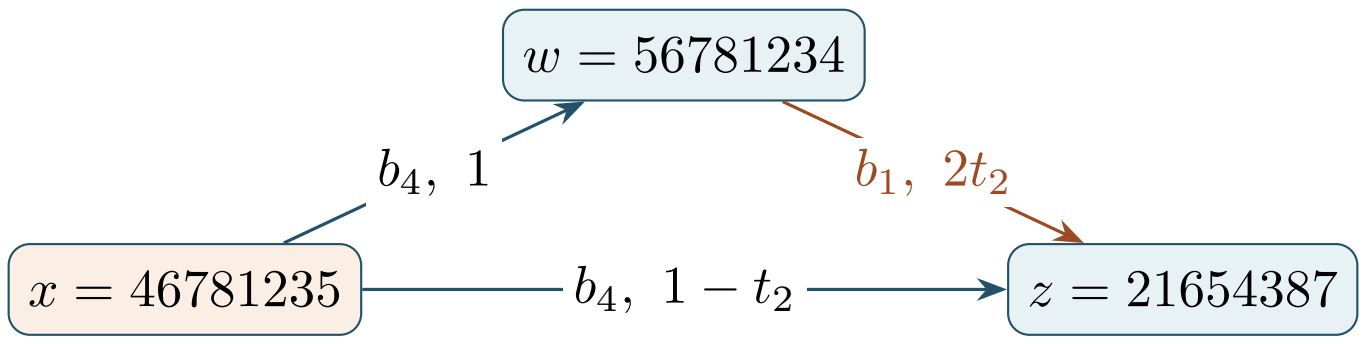
\begin{figure}[ht]
\centering
\begin{tikzpicture}[p/.style={draw=ink,rounded corners,fill=pale,
 minimum width=2.15cm,minimum height=.6cm,font=\small},
 arrow/.style={->,>=Stealth,semithick,draw=ink},
 lab/.style={midway,fill=white,inner sep=2pt,font=\small}]
\node[p,fill=gold] (x) at (0,0) {$x=46781235$};
\node[p] (w) at (3.3,1.55) {$w=56781234$};
\node[p] (z) at (6.6,0) {$z=21654387$};
\draw[arrow] (x)--node[lab] {$b_4,\ 1$}(w);
\draw[arrow] (x)--node[lab] {$b_4,\ 1-t_2$}(z);
\draw[arrow,warm] (w)--node[lab] {$b_1,\ 2t_2$}(z);
\end{tikzpicture}
\caption{Three arrows in the left $W$-graph, labelled by generator
and weight. The lengths of $x,w,z$ are $15,16,8$, respectively.}
\label{fig:switch}
\end{figure}

\begin{example}
Let us explain the weights in Figure~\ref{fig:switch}.
First set all parameters except $t_2$ to zero, so that
$A_x=C_x$, $A_z=C_z$, and $A_w=C_w+t_2C_z$.
The KL product $b_4C_x$ contains the terms $C_w+C_z$.
Since
\[
 C_w+C_z=A_w+(1-t_2)A_z,
\]
the two arrows out of $x$ have weights $1$ and $1-t_2$.

Now consider the product
\[
 b_1A_w=b_1C_w+t_2b_1C_z.
\]
Neither $C_w$ nor $C_z$ occurs in $b_1C_w$, while
$b_1C_z=2C_z$ since $s_1\in D_L(z)$. Thus the arrow
from $w$ to $z$ has weight $2t_2$. Nonnegativity of
the weights $1-t_2$ and $2t_2$ gives precisely
$0\leq t_2\leq 1$. Note that $w$ and $z$ both have
even length, so this new arrow violates the parity
condition whenever $t_2>0$.

The three weight formulas in the figure remain valid
throughout the cube, regardless of the other parameters.
Moreover, throughout the cube we have
\[
 [A_z](b_4A_x)=1-t_2,\qquad
 [A_z](A_xb_1)=1.
\]
Thus the left and right weights from $x$ to $z$ differ for
$0<t_2\le1$, illustrating Corollary~\ref{cor:weights}.
\end{example}

The computation gives the same bounds at every representative
$(v,w)\in\mathcal O_i$ in Table~\ref{tab:orbits}. On the left,
\[
 [A_v](b_sA_{sw})=1-t_i \quad(s\in D_L(w)),\qquad
 [A_v](b_sA_w)=2t_i \quad(s\in D_L(v)\setminus D_L(w)).
\]
The analogous formulas hold on the right. Thus each representative
already gives both bounds on its parameter.

\paragraph{Where can the first correction occur?}
Suppose $A_y=C_y$ for every $y$ with $\ell(y)<\ell(w)$.
Consider all products of the form
\[
 b_sC_{sw},\qquad s\in D_L(w),
 \qquad\text{or}\qquad
 C_{wt}b_t,\qquad t\in D_R(w).
\]
By Lemma~\ref{lem:generator}, each such product $T$ is
equal to $A_w$ plus a nonnegative linear combination of
basis elements of smaller length. By our assumption,
these basis elements agree with the corresponding KL elements.
It follows that
\begin{equation}\label{eq:first-correction}
 [C_v](A_w-C_w)\leq\min_T[C_v](T-C_w)
 \qquad(v<w).
\end{equation}
This is a version of Williamson's upper bound
\cite[Proposition~4.3]{Williamson}, but here we do not assume
that the coefficients on the left are nonnegative.

In $S_8$ the minimum on the right of \eqref{eq:first-correction} is
positive for exactly nine pairs, namely the representatives in
Table~\ref{tab:orbits}. Equivalently, these are the pairs $(v,w)$ for
which $C_v$ appears in every KL generator product leading to $C_w$.
The other $33$ pairs are then forced by Lemma~\ref{lem:transport}.
The first pair $(14327658,46718235)$ is Braden's hexagon example
\cite[Appendix, Theorem~A.14]{Williamson}.

Note also that for all $42$ pairs $(v,w)$ in the nine orbits
we have $\sh(v)\lhd\sh(w)$. Thus the correction terms disappear
when we pass to the quotient corresponding to a given shape.
In particular, all positive bases in $S_8$ give the same
$W$-graphs on individual cells. The arrows that distinguish
these bases from one another run between cells, as illustrated
in Figure~\ref{fig:switch}. This is no longer true in higher
rank: the KL and $p$-canonical bases can differ even within
a single cell \cite{LM}.

\begin{corollary}\label{cor:opt}
For $n\leq 8$, the KL basis is the unique minimizer in
Goertzen and Williamson's Problem~3.1 \cite{GW},
with the additional normalization $[w]A_w=1$ for every
$w\in S_n$.
\end{corollary}

\begin{proof}
First we check that the bases satisfying the conditions of
Goertzen and Williamson are positive in our sense. Their
normalized bases are Bruhat-unitriangular, satisfy $A_s=b_s$
and $A_{w_0}=\sum_{u\in S_n}u$, and have nonnegative structure
constants. Thus \Uax\ and \Gax\ hold. We will show that these two
conditions, together with
$A_{w_0}=\sum_{u\in S_n}u$, imply \Cax.

Suppose $u=sw<w$, and let $t$ be a right ascent of $w$.
Then $t$ is also a right ascent of $u$. Indeed, left
multiplication by $s$ exchanges two consecutive values,
and can change the relative order of two adjacent entries
only if they are precisely these two values. In that case,
however, $t$ would be a descent of $w$.

By length triangularity, the leading term of $A_wb_t$
in the basis $\cA$ is $A_{wt}$, with coefficient one.
Since $\ell(ut)=\ell(w)$ and $ut\ne w$, we have
\[
 [ut](A_wb_t)=[u]A_w=a_{u,w}.
\]
On the other hand, $A_{wt}$ contributes $a_{ut,wt}$ to
this coefficient, and by length triangularity the only
other basis element that can contribute is $A_{ut}$,
which occurs with a nonnegative coefficient. Thus
\[
 a_{u,w}\geq a_{ut,wt}.
\]
Repeating this argument along a sequence of right ascents
leading from $w$ to $w_0$, we obtain
\[
 a_{sw,w}\geq a_{sw_0,w_0}=1.
\]
The argument for right descents is similar. This proves
\Cax.

Conversely, all the positive bases in Theorem~\ref{thm:cube}
satisfy the conditions of Goertzen and Williamson: they are
fully positive, their coefficients in the permutation basis
are nonnegative, and the basis elements corresponding to
the simple reflections and the longest permutation are
unchanged.

For $n\leq 7$ there is only one such basis. For $n=8$,
increasing any of the nine parameters adds a positive
multiple of a nonempty sum of KL elements, and hence
strictly increases the total weight of the basis.
Thus the unique minimum is attained at $\mathbf t=0$,
which gives the KL basis.
\end{proof}

\section{Rigidity in arbitrary rank}\label{sec:rigidity}

In $S_8$, only $38$ of the $40320$ basis elements can vary.
Which basis elements are forced in arbitrary rank?
We will first show how to deduce rigidity in $S_n$ from
rigidity in smaller symmetric groups. We will then see that
even when $A_w$ can vary, many of its coefficients are
determined by our axioms.

\subsection{Parabolic shuffles}\label{subsec:shuffles}

Fix a standard parabolic subgroup $H=W_I$ of $S_n$,
and let $d$ be the shortest representative of a coset $Hd$.
In one-line notation, the values belonging to each block
of $H$ appear in increasing order in $d$. We can thus
view $d$ as a shuffle of these blocks.

For each $a\in H$, retain the terms of $A_{ad}$ belonging
to $Hd$ and remove the common right factor $d$. Denote the
resulting element of $\R[H]$ by
\[
 A^{(d)}_a=\sum_{c\in H}[cd]A_{ad}\,c.
\]
Since $\ell(cd)=\ell(c)+\ell(d)$ for every $c\in H$,
the elements $A^{(d)}_a$ form a length-unitriangular
basis of $\R[H]$.

\begin{example}
Let $H\simeq S_3$ be the subgroup of $S_4$ permuting
the values $1,2,3$, and let $d=1423$. Thus $Hd$ consists
of the six permutations with $4$ in the second position.
Take $a=3124\in H$, so that $ad=3412$.

By Example~\ref{ex:3412}, we know that
$A_{3412}=C_{3412}=B_{3412}+B_{1324}$.
Of the terms in this expansion, only
\[
 1423+2413+1432+3412
\]
belong to $Hd$. Removing the common right factor $d$
and identifying $H$ with $S_3$, we obtain
\[
 A^{(1423)}_{312}=123+213+132+312.
\]
Note that this is precisely the KL element $C_{312}$
in $\R[S_3]$.
\end{example}

How does this basis change when we exchange two adjacent
entries of $d$ belonging to different blocks?

\begin{theorem}[Parabolic shuffles]\label{thm:shuffle}
Let $\cA$ be a positive basis, and suppose $d$ and $d'=ds$
are shortest representatives of their respective cosets,
with $\ell(d')=\ell(d)+1$. Then for every $a\in H$ we have
\begin{equation}\label{eq:shuffle}
 A^{(d)}_a=A^{(d')}_a+\sum_{c<a}r_{c,a}A^{(d')}_c,
 \qquad r_{c,a}=[A_{cd'}](A_{ad}b_s)\geq 0.
\end{equation}
Moreover, the induced bases at the first shuffle $d=e$
and the last shuffle $d=p_Iw_0$ are positive bases of $\R[H]$.
\end{theorem}

\begin{example}
Continue with $H\simeq S_3$, $a=3124$ and $d=1423$.
Moving $4$ one position to the left gives
\[
 d'=ds_1=4123,\qquad ad'=4312.
\]
Recall the calculation from the introduction:
\[
 C_{3412}b_1=C_{4312}+C_{3142}+C_{3214}.
\]
Of the three basis elements on the right, only $C_{4312}$
is indexed by a permutation in $Hd'$, since $4$ must
now occupy the first position. Thus in \eqref{eq:shuffle}
all the coefficients $r_{c,a}$ are zero, and we obtain
\[
 A^{(1423)}_{312}=A^{(4123)}_{312}
 =123+213+132+312.
\]
\end{example}

\begin{proof}
We compute the restriction of $A_{ad}b_s=A_{ad}+A_{ad}s$
to the coset $Hd'$ in two ways.

First, suppose a permutation $cd'\in Hd'$ occurs in $A_{ad}$.
By Proposition~\ref{prop:support}, we have $cd'\leq ad$.
Since projection to shortest coset representatives preserves
Bruhat order \cite[Proposition~2.5.1]{BB}, this implies
$d'\leq d$, contradicting $\ell(d')=\ell(d)+1$.
Thus no permutation in $Hd'$ occurs in $A_{ad}$.

On the other hand, right multiplication by $s$ takes $Hd$
bijectively onto $Hd'$, sending $cd$ to $cd'$ for every
$c\in H$. Hence the terms of $A_{ad}b_s$ belonging to $Hd'$
are precisely
\[
 \sum_{c\in H}[cd]A_{ad}\,cd'.
\]
Removing the common right factor $d'$, we obtain $A^{(d)}_a$.

Now consider the expansion of $A_{ad}b_s$ in the basis $\cA$.
Since $d$ and $d'$ are shortest coset representatives,
length additivity gives $\ell(ad')=\ell(ad)+1$. Thus by
Lemma~\ref{lem:generator}, the leading term of this expansion
is $A_{ad'}$, with coefficient one, and all other coefficients
are nonnegative. By Bruhat triangularity, only basis elements
$A_z$ with $z\leq ad'$ can occur.

If such a $z$ does not belong to $Hd'$, its shortest coset
representative is strictly below $d'$ in Bruhat order.
By the same argument as above, $A_z$ contains no permutations
from $Hd'$. Thus only the basis elements $A_{cd'}$ can
contribute to the restriction. Moreover, $cd'\leq ad'$ if
and only if $c\leq a$. Restricting to $Hd'$ and removing
the common right factor $d'$, we obtain
\[
 A^{(d)}_a=A^{(d')}_a+
 \sum_{c<a}[A_{cd'}](A_{ad}b_s)\,A^{(d')}_c,
\]
as desired.

It remains to show that the induced bases at $d=e$ and
$d=p_Iw_0$ are positive. At either endpoint, $d^{-1}td$
is a simple reflection for every $t\in I$. Indeed,
conjugation by $p_I$ permutes the simple reflections in $I$,
while conjugation by $w_0$ permutes those of $S_n$.

Left multiplication by $b_t$ and right multiplication by
$b_{d^{-1}td}$ preserve both $Hd$ and its complement.
After restricting to $Hd$ and removing the common right
factor $d$, these two operations become left and right
multiplication by $b_t$ in $\R[H]$.

For $d=e$, Bruhat support implies that $A_a^{(e)}=A_a$
for every $a\in H$. Since these elements form a basis
of $\R[H]$, multiplication by $b_t$ on either side is
given by the corresponding entries of the original
generator matrices. Thus \Gax\ holds.
	
Now let $d=p_Iw_0$. Since $d$ is the largest shortest
coset representative, Bruhat support and the order-preserving
property of projection to shortest representatives imply
that every $A_z$ with $z\notin Hd$ vanishes upon restriction
to $Hd$.

Write
\[
 b_tA_{ad}=\sum_{z\in S_n}m_zA_z,\qquad m_z\geq0.
\]
Restricting both sides to $Hd$ and removing the common
right factor $d$, we obtain
\[
 b_tA_a^{(d)}=\sum_{c\in H}m_{cd}A_c^{(d)}.
\]
Since all the coefficients on the right are nonnegative,
left multiplication by $b_t$ has a nonnegative matrix
in the induced basis. The argument for right multiplication
is similar, using $A_{ad}b_{d^{-1}td}$. Thus the induced
basis satisfies \Gax.

Finally, \Uax\ follows from length additivity.
Every simple coatom of $a$ in $H$ corresponds to a simple
coatom of $ad$ in $S_n$ at either endpoint. Thus the induced
bases also satisfy \Cax.
\end{proof}

Suppose we know that all positive bases of $\R[H]$ agree
at a particular permutation $a$. Since the bases corresponding
to $d=e$ and $d=p_Iw_0$ are both positive, we must have
$A^{(e)}_a=A^{(p_Iw_0)}_a$. The nonnegativity of the
coefficients in \eqref{eq:shuffle} then leaves no room
for any additional terms as we pass from one shuffle to
the next. As we show below, this forces $A^{(d)}_a$ to be
independent of $d$. Thus knowing a single basis element
in a smaller symmetric group determines certain coefficients
in every positive basis of $\R[S_n]$.

\begin{corollary}\label{cor:shuffle}
Let $H$ be the standard parabolic subgroup permuting a
block of $k$ consecutive values and fixing the others.
Suppose that the basis element indexed by $a\in H$ is the
same in every positive basis of $\R[H]$. Let $C^H$ denote
the KL basis of $\R[H]$.

Then for every positive basis $\cA$ of $\R[S_n]$ and
every $c\in H$ we have
\[
\begin{aligned}
 [cd]A_{ad}&=[cd]C_{ad}=[c]C^H_a
 &&\text{if $d$ is shortest in $Hd$},\\
 [dc]A_{da}&=[dc]C_{da}=[c]C^H_a
 &&\text{if $d$ is shortest in $dH$}.
\end{aligned}
\]
In particular, both formulas hold for all $a,c\in H$
when $k\leq 7$.
\end{corollary}

\begin{proof}
Every shuffle $d$ lies on an increasing path from $e$
to the last shuffle $d_*=p_Iw_0$. Indeed, by length
additivity we have
\[
 \ell(d^{-1}d_*)
 =\ell(w_0)-\ell(p_I)-\ell(d)
 =\ell(d_*)-\ell(d).
\]
Thus we can choose a reduced word for $d_*$ beginning
with a reduced word for $d$. Since every prefix of a
reduced word for $d_*$ is again a shortest coset
representative, we obtain the desired path.

By Theorem~\ref{thm:shuffle}, the bases corresponding
to $e$ and $d_*$ are positive. By our assumption,
\[
 A_a^{(e)}=C_a^H=A_a^{(d_*)}.
\]
Starting with $A_a^{(e)}$, we successively apply
\eqref{eq:shuffle} to express it in the bases along
the path. At every step, a basis element is replaced
by the element with the same index plus a nonnegative
linear combination of other basis elements. Thus if
a term with an index other than $a$ appears with a
positive coefficient at any step, it must still appear
with a positive coefficient at the last step.
But the final expansion consists of $A_a^{(d_*)}$ alone.
It follows that
\[
 A_a^{(d)}=C_a^H
\]
at every shuffle $d$. By the definition of $A_a^{(d)}$,
this gives $[cd]A_{ad}=[c]C_a^H$.
Applying the same argument to the KL basis gives
$[cd]C_{ad}=[c]C_a^H$.

The formulas for cosets $dH$ follow by interchanging
left and right multiplication. For $k\leq 7$, our
hypothesis holds for every $a\in H$ by
Theorem~\ref{thm:cube}.
\end{proof}

\begin{example}\label{ex:shuffle-nine}
Let $H$ be the subgroup of $S_9$ permuting the values
$1,2,3,4$. Take $a=3412$ in $H$ and $d=192345678$.
Since the values $1,2,3,4$ appear in increasing order
in $d$, it is the shortest representative of the coset
$Hd$. We have $ad=394125678$. Taking $c=e$ in
Corollary~\ref{cor:shuffle}, we obtain
\[
 [192345678]A_{394125678}=[1234]C_{3412}=2
\]
for every positive basis of $\R[S_9]$, where the last
equality follows from \eqref{eq:good}.
\end{example}

The bound of seven in Corollary~\ref{cor:shuffle} is sharp.
Indeed, in $S_8$ the $2$-canonical basis element corresponding
to $w=62845173$ is $C_w+C_v$, where $v=21654387$ (see
Table~\ref{tab:orbits}). Thus already for a block of size
eight the coefficients need not agree with those of the
KL basis.

\subsection{Avoiding $2341$ or $4123$}

Recall that a permutation avoids a pattern if no subsequence
of its entries has the same relative order as the pattern.
We will use the following simple observation: if $w$ avoids
$2341$ and $w_k=1$, then its first $k$ entries avoid $123$.
Indeed, any increasing triple preceding the $1$ would form
an occurrence of $2341$ together with it.

\begin{theorem}\label{thm:avoid2341}
If $w$ avoids at least one of the patterns $2341$ and $4123$,
then $A_w=C_w$ in every positive basis.
\end{theorem}

\begin{proof}
Let $\iota$ be the linear map on $\R[S_n]$ sending each
permutation to its inverse. Since inversion preserves length,
interchanges left and right simple coatoms, and reverses the
order of multiplication, the basis $(\iota(A_{w^{-1}}):w\in S_n)$
is again positive. Moreover, by the classical symmetry
$P_{u,w}(q)=P_{u^{-1},w^{-1}}(q)$
\cite[Ch.~5, Exercise~12]{BB}, we have
$\iota(C_w)=C_{w^{-1}}$.
Since $(2341)^{-1}=4123$, it suffices to consider
$2341$-avoiding permutations.

We induct on $n$, with the case $n=1$ being immediate.
Fix a positive basis $\cA$ and suppose that $X_{v,w}\ne0$
in \eqref{eq:change} for some $2341$-avoiding permutation $w$.
Let
\[
 i=v^{-1}(1),\qquad k=w^{-1}(1)
\]
be the positions of $1$ in $v$ and $w$, respectively.
Since $v<w$ in Bruhat order, we have $i\leq k$.
Among all such pairs $(v,w)$, choose one for which $i$
is as large as possible.

First suppose $i=k$. Let $H$ be the subgroup permuting
the values $2,\ldots,n$. The permutations with $1$ in
position $k$ form a coset $Hd$, where $d$ is its shortest
representative. Write $w=ad$ with $a\in H$. Under the
identification of $H$ with $S_{n-1}$, the permutation $a$
is obtained from $w$ by deleting $1$ and standardizing.
In particular, $a$ avoids $2341$.

By induction and Corollary~\ref{cor:shuffle}, the coefficients
of $A_w$ and $C_w$ agree on $Hd$. Now restrict both sides of
\[
 A_w-C_w=\sum_{z<w}X_{z,w}C_z
\]
to $Hd$. By Bruhat support, the terms indexed by permutations
$z$ with $1$ to the left of position $k$ vanish upon restriction.
The remaining terms are indexed by permutations in $Hd$,
and their restrictions are linearly independent by length
triangularity. Since $v\in Hd$, we obtain $X_{v,w}=0$,
a contradiction.

Now suppose $i<k$. We will use a simultaneous star move
to move the $1$ in $v$ one position to the right.
Since $v_i=1$, we have $v_i<v_{i+1}$. By descent containment
$D_R(v)\supseteq D_R(w)$, we also have $w_i<w_{i+1}$.
In particular, $i+1<k$.

Since the first $k$ entries of $w$ avoid $123$, we must have
$w_{i+1}>w_{i+2}$. By descent containment again, we have
$v_{i+1}>v_{i+2}$. Thus the right star operation on positions
$i,i+1,i+2$ is defined for both $v$ and $w$. In terms of
relative orders, the two moves are
\[
 \begin{array}{ll}
 132\longmapsto312 & \text{in }v,\\
 132\longmapsto312\quad\text{or}\quad231\longmapsto213
 & \text{in }w.
 \end{array}
\]
In particular, the resulting permutation $v^*$ has $1$
in position $i+1$, and by Lemma~\ref{lem:transport}
we have $X_{v^*,w^*}=X_{v,w}\ne0$.

It remains to show that $w^*$ still avoids $2341$.
Since Knuth moves preserve the length of a longest increasing
subsequence, the first $k$ entries of $w^*$ still avoid $123$.
Thus any occurrence of $2341$ in $w^*$ would have to end
at some position $j>k$.

Such an occurrence would require an increasing triple
among the entries preceding $w_j$ and greater than $w_j$.
Consider the effect of our Knuth move on this subsequence.
If all three entries involved in the move are greater than
$w_j$, they remain consecutive in the subsequence, and
the Knuth move preserves the length of its longest
increasing subsequence. Otherwise, at least the smallest
of the three entries is omitted, and the remaining entries
stay in the same relative order. In either case, no new
increasing triple can appear.

Thus $w^*$ avoids $2341$, and the pair $(v^*,w^*)$
contradicts the maximality of $i$.
\end{proof}

Note that an arbitrary star move need not preserve
$2341$-avoidance. For instance, reversing the move in
Example~\ref{ex:24513} takes $24153$ to $24513$,
creating an occurrence of $2341$ on the entries $2451$.

In particular, the theorem applies to every $123$-avoiding
permutation, since both $2341$ and $4123$ contain $123$.
It also strengthens the conclusion of
Example~\ref{ex:shuffle-nine}: since $394125678$ avoids
$2341$, we now have $A_{394125678}=C_{394125678}$.

\subsection{Local smoothness}\label{subsec:local}

So far we have asked when an entire basis element is
determined by our axioms. We now ask when an individual
coefficient is determined.

For $x\leq w$, call the pair $(x,w)$ \emph{smooth} if
$P_{x,w}(q)=1$, or equivalently, $P_{x,w}(1)=1$, since
KL polynomials have nonnegative coefficients and constant
term one. Geometrically, this means that the Schubert
variety $X_w$ is smooth at the fixed point indexed by $x$
\cite[\S2.1]{Lapid}. By monotonicity of KL polynomials
\cite{Irving,BM,Plaza}, if $(x,w)$ is smooth, then so is
$(y,w)$ for every $x\leq y\leq w$.

\begin{theorem}[Local smoothness]\label{thm:local}
If $(x,w)$ is smooth, then $[x]A_w=1$ in every positive basis.
In fact, it suffices to assume \Uax\ and require \Cax\
and \Gax\ only on the left, or only on the right.
\end{theorem}

In particular, the theorem applies to every solution of
the one-sided problem of Goertzen and Williamson
\cite[Problem~3.5]{GW}.

For the $p$-canonical bases, the conclusion also follows
from the fact that the corresponding parity sheaf is
constant up to a shift on the smooth locus
\cite[proof of Proposition~8.7]{FW}.

\begin{corollary}[Smooth permutations]\label{thm:smooth}
If $w$ avoids both $3412$ and $4231$, then
\[
 A_w=C_w=B_w=\sum_{x\leq w}x.
\]
\end{corollary}

\begin{proof}
By the smoothness criterion of Lakshmibai and Sandhya
\cite{LS}, every pair $(x,w)$ with $x\leq w$ is smooth.
Thus by Theorem~\ref{thm:local} all the coefficients of
$A_w$ on $[e,w]$ are one. All other coefficients vanish
by Proposition~\ref{prop:support}.
\end{proof}

\begin{example}
Recall from \eqref{eq:good} that
\[
 C_{3412}=B_{3412}+B_{1324}.
\]
Since $3412$ avoids $2341$, Theorem~\ref{thm:avoid2341}
forces the entire basis element $A_{3412}$.
On the other hand, Theorem~\ref{thm:local} determines
every coefficient on $[e,3412]$ except those of $e$
and $s_2$, even under the one-sided assumptions.
\end{example}

\lead{Moving both ends of an interval}
The proof of Theorem~\ref{thm:local} relies on the following
property of smooth pairs in Bruhat order. We defer its
proof to Section~\ref{subsec:two-moves}.

\begin{theorem}[Two moves]\label{thm:two-moves}
Let $x<w$ be a smooth pair with $D_R(w)\subseteq D_R(x)$.
Then there exist simple reflections $s,t$ such that
\[
 \begin{array}{lll}
 \textup{(a)} & xt>x, & xt\not\leq w,\\
 \textup{(b)} & ws<w, & x\not\leq ws.
 \end{array}
\]
\end{theorem}

By descent containment, $t$ is a right ascent of both $x$ and $w$,
while $s$ is a right descent of both.

\begin{gridremark}
After inversion, part~(a) is equivalent to a conjecture of
Umutabazi \cite[Conjecture~4.5]{Umutabazi}. He conjectured that
for every smooth pair $x<w$ there is a simple reflection
$s\notin D_L(x)$ with $sx\not\leq w$ or $sw<w$.
Indeed, if $D_L(w)\not\subseteq D_L(x)$, any
$s\in D_L(w)\setminus D_L(x)$ works.
Taking $(x,w)=(w_0v,w_0u)$ and conjugating $s$ by $w_0$ gives
the type~$A$ case of Conjecture~2 of Bump and Nakasuji \cite{BN}.

By Umutabazi \cite[Corollaries~4.7 and~4.8, Theorem~4.9]{Umutabazi}
and Delanoy \cite[Proposition~1.22]{Delanoy}, it follows that
$(x,w)$ is smooth if and only if the dual of $[x,w]$ is a zircon,
or equivalently, if and only if this dual is isomorphic to a lower
Bruhat interval $[e,z]$, possibly in a different Coxeter group.
\end{gridremark}

\begin{example}
Take $x=1243$ and $w=2341$. The two common right ascents
are $s_1$ and $s_2$, but only $s_2$ satisfies part (a):
\[
 xs_1=2143\leq w,\qquad xs_2=1423\not\leq w.
\]
The only common right descent is $s_3$, and it satisfies
part (b), since
\[
 x=1243\not\leq2314=ws_3.
\]
\end{example}

\begin{proof}[Proof of Theorem~\ref{thm:local} assuming
Theorem~\ref{thm:two-moves}]
Since inversion interchanges left and right multiplication
and takes $C_w$ to $C_{w^{-1}}$, we may assume that
\Cax\ and \Gax\ hold on the right.

We expand the KL basis in the basis $\cA$, writing
\[
 C_w=A_w+\sum_{x<w}Y_{x,w}A_x.
\]
By Lemma~\ref{lem:generator}, if $Y_{x,w}\ne0$, then
$D_R(w)\subseteq D_R(x)$. We will show that $Y_{x,w}=0$
for every smooth pair $x<w$. This suffices to prove the
theorem: by Bruhat support, only terms indexed by $y\geq x$
can contribute to the coefficient of $x$ in the above
expansion, and all such pairs $(y,w)$ are smooth.

We induct on the length difference $d=\ell(w)-\ell(x)>0$.
Suppose the assertion holds for all smaller differences.
Let $(x,w)$ be a smooth pair of length difference $d$,
and let $t$ be a common right ascent of $x$ and $w$ such
that $xt\not\leq w$. We claim that $(xt,wt)$ is also smooth
and that
\begin{equation}\label{eq:move-up}
 Y_{xt,wt}=Y_{x,w}+[A_{xt}](A_wb_t)\geq Y_{x,w}.
\end{equation}

The KL generator formula \cite{KL} gives
\[
 C_wb_t=C_{wt}+
 \sum_{\substack{z<w\\zt<z}}\mu(z,w)C_z.
\]
Since $xt\not\leq w$, none of the terms $C_z$ in the sum
can contribute to the coefficient of $xt$. Comparing
the coefficients of $xt$ on both sides, we get
\[
 P_{xt,wt}(1)=P_{x,w}(1)=1.
\]
Thus $(xt,wt)$ is smooth.

Now compare the coefficients of $A_{xt}$ in the same
identity. Again, by Bruhat triangularity, none of the
terms $C_z$ in the sum can contribute. On the left,
expand $C_w$ in the basis $\cA$:
\[
 C_wb_t=A_wb_t+\sum_{y<w}Y_{y,w}A_yb_t.
\]
If $A_{xt}$ occurs in $A_yb_t$, then by Bruhat support
we must have $xt\leq y$ or $xt\leq yt$. The first is
impossible since $y\leq w$, while the second implies
$x\leq y$ by the lifting property. For $x<y<w$ the pair
$(y,w)$ is smooth and has smaller length difference,
so $Y_{y,w}=0$ by induction. Thus only $A_wb_t$ and
$Y_{x,w}A_xb_t$ can contribute. Since
$[A_{xt}](A_xb_t)=1$, we obtain \eqref{eq:move-up}.

Suppose now that there is a smooth pair $(x,w)$ of length
difference $d$ with $Y_{x,w}>0$. Choose such a pair with
$\ell(w)$ as large as possible. By part (a) of
Theorem~\ref{thm:two-moves}, there is a common right ascent
$t$ with $xt\not\leq w$. By \eqref{eq:move-up}, the pair
$(xt,wt)$ is smooth and satisfies
\[
 Y_{xt,wt}\geq Y_{x,w}>0.
\]
Since the length difference is unchanged and
$\ell(wt)=\ell(w)+1$, this contradicts our choice of $(x,w)$.

Similarly, suppose there is a smooth pair $(x,w)$ of length
difference $d$ with $Y_{x,w}<0$, and choose such a pair
with $\ell(w)$ as small as possible. By part (b) of
Theorem~\ref{thm:two-moves}, there is a common right descent
$s$ with $x\not\leq ws$. Comparing the coefficients of $x$
in the KL generator formula for $C_{ws}b_s$ gives
\[
 P_{xs,ws}(1)=P_{x,w}(1)=1.
\]
We can therefore apply \eqref{eq:move-up} to the smooth
pair $(xs,ws)$ and the common ascent $s$, obtaining
\[
 Y_{xs,ws}\leq Y_{x,w}<0.
\]
Since $\ell(ws)=\ell(w)-1$, this again contradicts our
choice of $(x,w)$.

We conclude that $Y_{x,w}=0$ for every smooth pair of
length difference $d$, completing the induction.
\end{proof}

We can now add two more restrictions to the list of
possible corrections in Section~\ref{sec:small}.

\begin{corollary}\label{cor:singular-corrections}
If $X_{v,w}\ne0$ in \eqref{eq:change}, then $w$ contains
both $2341$ and $4123$, and $P_{v,w}(1)>1$.
The same holds for every pair in the simultaneous star
orbit of $(v,w)$.
\end{corollary}

\begin{proof}
The pattern conditions follow from Theorem~\ref{thm:avoid2341}.
If $(v,w)$ were smooth, $A_w-C_w$ would vanish on $[v,w]$
by Theorem~\ref{thm:local}. By Bruhat triangularity its
coefficient at $C_v$ would then vanish as well.
Now apply Lemma~\ref{lem:transport}.
\end{proof}

\lead{A criterion in terms of reduced words}
Which coefficients are forced to be one? We can answer this
question without computing KL polynomials. In what follows,
we distinguish subwords by the positions they occupy.

\begin{corollary}\label{cor:reduced-word}
Let $x\leq w$. Then $[x]A_w=1$ in every positive basis if and
only if some reduced word for $w_0x$ contains exactly one
reduced subword for $w_0w$.
\end{corollary}

The choice of reduced word matters. For example, take $x=e$
and $w=312$. The two reduced words for $w_0x=321$ are
$s_1s_2s_1$ and $s_2s_1s_2$. The letter $w_0w=s_2$ occurs
once in the first and twice in the second.

\begin{proof}
By Theorem~\ref{thm:local} and the fact that the KL basis is
positive, the condition on the coefficient is equivalent to
smoothness of $(x,w)$.

Suppose $(x,w)$ is smooth. We construct the word by induction
on $\ell(w_0x)$. If $x=w$, any reduced word for $w_0x$ works.
For $x<w$, we choose a right ascent $t$ of $x$ as the last
letter of our word.

If $D_R(w)\not\subseteq D_R(x)$, take $t\in D_R(w)\setminus D_R(x)$.
By lifting, $xt\leq w$, so $(xt,w)$ is smooth. Take the reduced
word for $w_0xt$ given by induction and append $t$. Since $t$ is
a right ascent of $w_0w$, no reduced subword for $w_0w$ can use
the last letter.

Otherwise Theorem~\ref{thm:two-moves}(a) gives a common right
ascent $t$ with $xt\not\leq w$. As we saw in the proof of
Theorem~\ref{thm:local}, $(xt,wt)$ is smooth. Again take the
reduced word for $w_0xt$ given by induction and append $t$.
This time $w_0w\not\leq w_0xt$, so every reduced subword for
$w_0w$ must use the last letter. Removing it gives the unique
reduced subword for $w_0wt$ in the prefix.

Conversely, fix such a word for $w_0x$ and mark the unique
reduced subword for $w_0w$. For each transposition $\tau$ with
$x<x\tau\leq w$, we have $w_0w\leq w_0x\tau<w_0x$. By strong
exchange, deleting one letter gives a word for $w_0x\tau$.
This word still contains a reduced subword for $w_0w$.
Indeed, we can reduce it by further deletions and then apply
the subword criterion. Thus the deleted letter was unmarked. Distinct
transpositions delete distinct letters, so there are at most
$\ell(w_0x)-\ell(w_0w)=\ell(w)-\ell(x)$ such transpositions.
By the smoothness criterion recalled at the start of
Section~\ref{subsec:two-moves}, the pair $(x,w)$ is smooth.
\end{proof}

For related smoothness criteria, see
\cite[Theorem~1.3]{GK} and \cite[Theorem~2.12]{Elek}.
The latter also implies the converse direction of our proof.

\subsection{Proof of Theorem~\ref{thm:two-moves}}\label{subsec:two-moves}

\lead{Counting transpositions}
To prove Theorem~\ref{thm:two-moves}, we use a combinatorial
criterion for local smoothness. For $y\leq w$, let
\[
 \mathcal R(y,w)=
 \{\tau:\tau\text{ is a transposition and }y<y\tau\leq w\}.
\]
In other words, we consider all exchanges of two entries
of $y$ that increase its length and keep the resulting
permutation below $w$ in Bruhat order.
By the tangent space formula of Lakshmibai and Seshadri
\cite{LSesh}, we have
\[
 |\mathcal R(y,w)|\geq\ell(w)-\ell(y),
\]
with equality if and only if $(y,w)$ is smooth
\cite[\S2.1]{Lapid}.

We will also use another consequence of smoothness.
Suppose $(y,w)$ is smooth and $\sigma,\tau\in\mathcal R(y,w)$
are distinct transpositions, with $y\lessdot y\sigma$.
Then at least one of the two orders of applying these
transpositions gives a permutation below $w$:
\begin{equation}\label{eq:two-orders}
 y\sigma\tau\leq w \qquad\text{or}\qquad y\tau\sigma\leq w.
\end{equation}
This follows from Gasharov's map \cite{Gasharov};
see \cite[Corollary~3.5]{Lapid}.

\begin{figure}[ht]
\centering
\begin{tikzpicture}[x=1cm,y=1cm,
 pt/.style={circle,draw=ink,fill=pale,minimum size=5.6mm,inner sep=0pt,
            font=\small},
 edge/.style={draw=ink,line width=.65pt}]
 \begin{scope}
 \node at (0,2.1) {$x=13572468$};
 \foreach \j/\k/\pos in {1/5/-2.1,2/6/-.7,3/7/.7,4/8/2.1}{
   \node[pt] (a\j) at (\pos,.78) {\j};
   \node[pt] (a\k) at (\pos,-.78) {\k};
   \draw[edge] (a\j)--(a\k);
 }
 \foreach \j/\k in {1/2,2/3,3/4,5/6,6/7,7/8}
    \draw[edge] (a\j)--(a\k);
 \end{scope}
 \begin{scope}[xshift=7.15cm]
 \node at (0,2.1) {$v=21654387$};
 \foreach \j/\pos in {1/-2.46,2/-.86,7/.86,8/2.46}
    \node[pt] (b\j) at (\pos,0) {\j};
 \foreach \j/\pos in {3/1.42,4/.62,5/-.62,6/-1.42}
    \node[pt] (b\j) at (0,\pos) {\j};
 \foreach \j in {1,2,7,8}
   \foreach \k in {3,4,5,6}
     \draw[edge] (b\j)--(b\k);
 \end{scope}
\end{tikzpicture}
\caption{Join positions $i,j$ if exchanging their entries
increases length and keeps the permutation below $62845173$
in Bruhat order. The graph on the left has ten edges,
while the graph on the right has sixteen.}
\label{fig:local}
\end{figure}
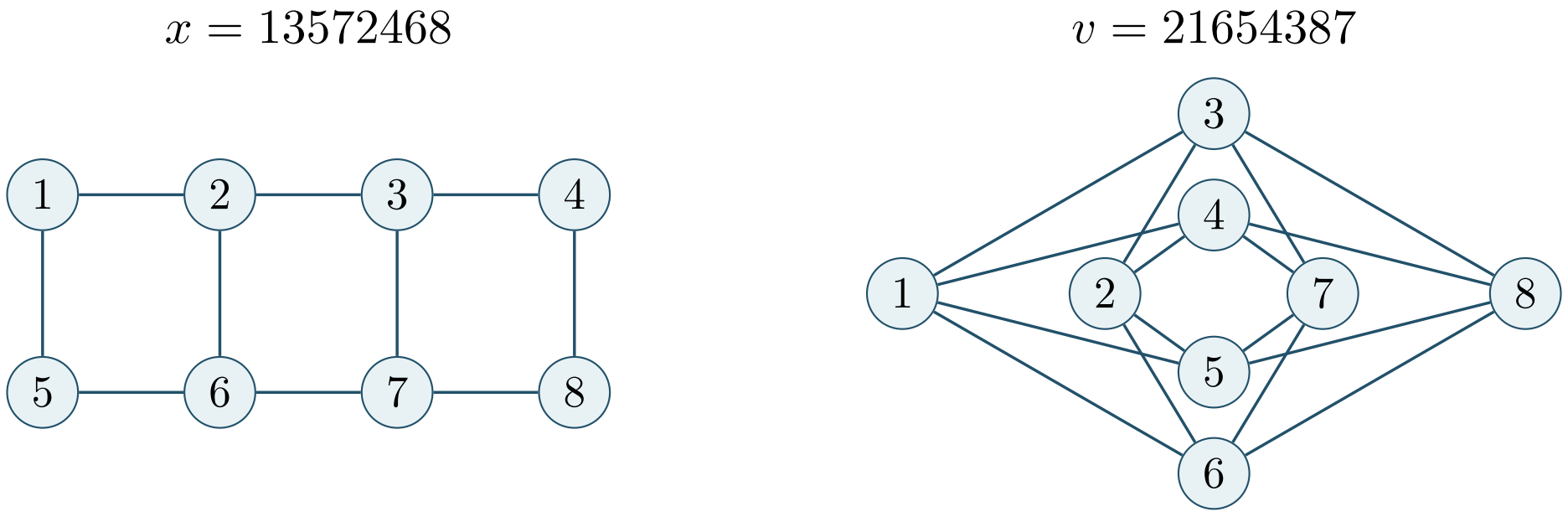

\begin{example}\label{ex:local-ladder}
Take $w=62845173$, one of the $38$ permutations in $S_8$
whose basis elements can vary. By
Theorem~\ref{thm:cube},
\[
 A_w=C_w+t_3 C_{21654387}.
\]
Figure~\ref{fig:local} shows $\mathcal R(x,w)$ and $\mathcal R(v,w)$
for $x=13572468$ and $v=21654387$. At $x$ we have exactly
$16-6=10$ transpositions, while at $v$ we have $16$ instead of
$16-8=8$. Thus $X_w$ is smooth at $x$ and singular at $v$.
In this example the coefficient at $v$ does vary. We have
\[
 [x]A_w=1,\qquad [v]A_w=P_{v,w}(1)+t_3=15+t_3.
\]
\end{example}

\lead{Tight rank inequalities}
Recall the rank criterion for Bruhat order. For $0\leq i,j\leq n$
put
\[
 r_z(i,j)=\#\{a\leq i:z_a\leq j\},\qquad
 \delta_i(j)=r_x(i,j)-r_w(i,j).
\]
Then $x\leq w$ if and only if $\delta_i(j)\geq0$ for all
$i,j$. We say that $j$ is \emph{tight} at the cut after
position $i$ if $\delta_i(j)=0$. Note that $0$ and $n$
are tight at every cut.

Suppose $c<d$ and $x_c<x_d$. Exchanging these two entries
decreases $r_x(i,j)$ by one on the rectangle
\[
 c\leq i<d,\qquad x_c\leq j<x_d,
\]
and leaves all other ranks unchanged. Thus the resulting
permutation is below $w$ if and only if there is no tight
inequality in this rectangle.

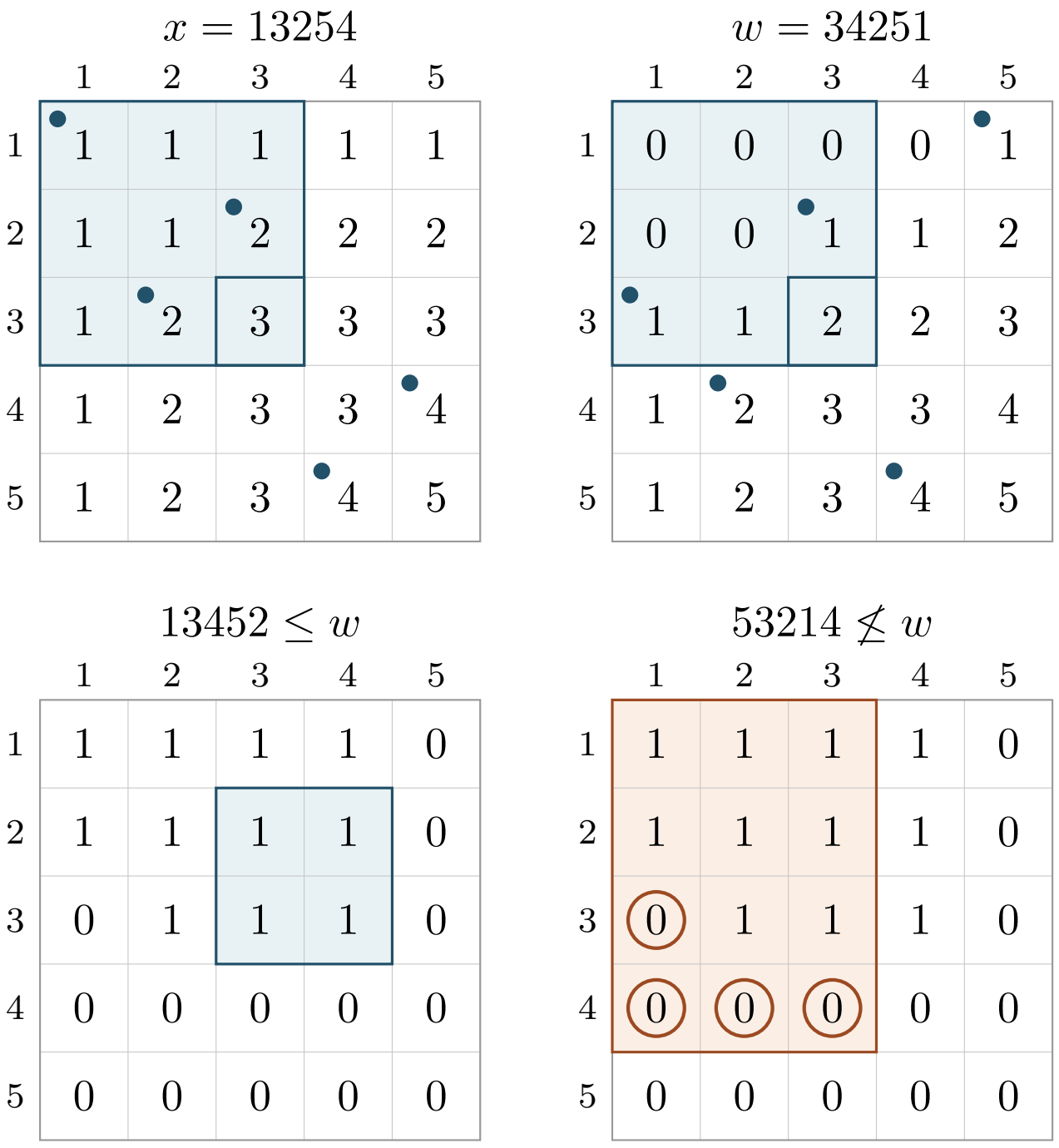
\begin{figure}[ht]
\centering
\begin{tikzpicture}[x=.70cm,y=-.70cm,
every node/.style={font=\small}]

\def\rankgrid{%
  \foreach \k in {0,...,5}{
    \draw[gray!45,very thin] (\k,0)--(\k,5);
    \draw[gray!45,very thin] (0,\k)--(5,\k);
  }
  \draw[gray!80] (0,0) rectangle (5,5);
  \foreach \k in {1,...,5}{
    \node[font=\scriptsize] at ({\k-.5},-.28) {$\k$};
    \node[font=\scriptsize] at (-.28,{\k-.5}) {$\k$};
  }
}

\def\rankrow#1#2{%
  \foreach \val [count=\ii] in {#2}{
    \node at ({\ii-.5},{#1-.5}) {$\val$};
  }%
}

\def\permdots#1{%
  \foreach \val [count=\ii] in {#1}{
    \fill[ink] ({\ii-.80},{\val-.80})
      circle[radius=1.9pt];
  }%
}

\def\deltaranks{%
  \rankrow{1}{1,1,1,1,0}
  \rankrow{2}{1,1,1,1,0}
  \rankrow{3}{0,1,1,1,0}
  \rankrow{4}{0,0,0,0,0}
  \rankrow{5}{0,0,0,0,0}
}

\begin{scope}
  \fill[pale] (0,0) rectangle (3,3);
  \rankgrid
  \draw[ink,semithick] (0,0) rectangle (3,3);
  \draw[ink,semithick] (2,2) rectangle (3,3);
  \rankrow{1}{1,1,1,1,1}
  \rankrow{2}{1,1,2,2,2}
  \rankrow{3}{1,2,3,3,3}
  \rankrow{4}{1,2,3,3,4}
  \rankrow{5}{1,2,3,4,5}
  \permdots{1,3,2,5,4}
  \node at (2.5,-.85) {$x=13254$};
\end{scope}

\begin{scope}[shift={(6.5,0)}]
  \fill[pale] (0,0) rectangle (3,3);
  \rankgrid
  \draw[ink,semithick] (0,0) rectangle (3,3);
  \draw[ink,semithick] (2,2) rectangle (3,3);
  \rankrow{1}{0,0,0,0,1}
  \rankrow{2}{0,0,1,1,2}
  \rankrow{3}{1,1,2,2,3}
  \rankrow{4}{1,2,3,3,4}
  \rankrow{5}{1,2,3,4,5}
  \permdots{3,4,2,5,1}
  \node at (2.5,-.85) {$w=34251$};
\end{scope}

\begin{scope}[shift={(0,6.8)}]
  \fill[pale] (2,1) rectangle (4,3);
  \rankgrid
  \draw[ink,semithick] (2,1) rectangle (4,3);
  \deltaranks
  \node at (2.5,-.85) {$13452\leq w$};
\end{scope}

\begin{scope}[shift={(6.5,6.8)}]
  \fill[gold] (0,0) rectangle (3,4);
  \rankgrid
  \draw[warm,semithick] (0,0) rectangle (3,4);
  \deltaranks
  \foreach \i/\j in {1/3,1/4,2/4,3/4}
    \draw[warm,thick] ({\i-.5},{\j-.5}) circle[radius=.32];
  \node at (2.5,-.85) {$53214\not\leq w$};
\end{scope}

\end{tikzpicture}
\caption{Rank counts and the effect of exchanging two entries.}
\label{fig:tight-rectangle}
\end{figure}

\begin{example}
Take $x=13254$ and $w=34251$, as in
Figure~\ref{fig:tight-rectangle}.
In the top row, a dot in column $i$ and row $j$ indicates
that the entry in position $i$ is $j$. The number in each
cell counts the dots weakly above and to its left.
The shaded squares illustrate $r_x(3,3)=3$ and $r_w(3,3)=2$.

Both grids in the bottom row show the rank differences
$\delta_i(j)$. Exchanging $2$ and $4$ in $x$ decreases
the four numbers in the blue rectangle by one. They
remain nonnegative, so $13452\leq w$.
On the other hand, exchanging $1$ and $5$ decreases
the numbers in the tan rectangle by one. The four
circled zeros become negative, so $53214\not\leq w$.
\end{example}

\begin{proof}[Proof of Theorem~\ref{thm:two-moves}(a)]
Among all ascents $x_i<x_{i+1}$ of $x$, choose one for
which $u=x_i$ is smallest. If $xs_i\not\leq w$, we are done.

Otherwise, consider moving $u$ to the right by successive
adjacent transpositions. Write
\[
 y^{(p)}=xs_i s_{i+1}\cdots s_{p-1}\qquad(p\geq i),
\]
so that $u$ occupies position $p$ in $y^{(p)}$.
Choose the largest $p\geq i$ such that
$x_p<x_{p+1}$ and $y^{(p+1)}\leq w$. Our assumption
ensures that we can take at least $p=i$.

Since $x_p<x_{p+1}$, the smallest entry among
$x_1,\ldots,x_{p+1}$ is not the last one and therefore
begins an ascent of $x$. By our choice of $u$, this
smallest entry must be $u$. In particular, every step
of moving $u$ to position $p+1$ increases length.

Put $y=y^{(p)}$. Then $x\leq y<ys_p\leq w$.
Moreover, $ws_p>w$, since $s_p$ is an ascent of $x$
and $D_R(w)\subseteq D_R(x)$. Since $(x,w)$ is smooth,
so is $(y,w)$. Thus
\[
 |\mathcal R(y,ws_p)|
 \geq\ell(w)+1-\ell(y)
 =|\mathcal R(y,w)|+1.
\]
Consequently, there is a transposition $\tau$ such that
\[
 y<y\tau\leq ws_p,\qquad y\tau\not\leq w.
\]
By the lifting property, $y\tau$ must have a right
descent at $p$.

Recall that $y_p=u$ and $y_{p+1}=x_{p+1}$. How can a
length-increasing transposition create a descent at $p$?
The transposition cannot be $s_p$, since $ys_p\leq w$.
Nor can it bring an entry smaller than $u$ into position
$p+1$ from the left, since there is no such entry.
Thus $\tau=(p,b)$ for some $b>p+1$ with $x_b>x_{p+1}$.

Let $r$ be the first position after $p$ such that
$x_r\geq x_b$. Then $p+1<r\leq b$ and $x_{r-1}<x_b\leq x_r$.
By maximality of $p$, we have $y^{(r)}\not\leq w$:
otherwise we could have chosen $r-1$ in place of $p$.

Consider a rank inequality violated by $y^{(r)}$.
At cuts $q\leq p$, its prefixes agree up to order
with those of $ys_p$, and at cuts $q\geq r$ they agree
up to order with those of $x$. Since both $ys_p$ and
$x$ are below $w$, the violated inequality must occur
at some cut $p<q<r$.

At such a cut, moving $u$ to position $r$ replaces $u$
by $x_{q+1}$ in the prefix of length $q$. Thus there is
a tight value $j$ at this cut with
\[
 u\leq j<x_{q+1}.
\]
On the other hand, the prefix of length $q$ of $y\tau$
is obtained from that of $x$ by replacing $u$ with $x_b$.
Since $q>p$, the prefixes of length $q$ of $w$ and $ws_p$
agree up to order. Thus $y\tau\leq ws_p$ implies that
$x_b\leq j$: otherwise $y\tau$ would violate the same
rank inequality.

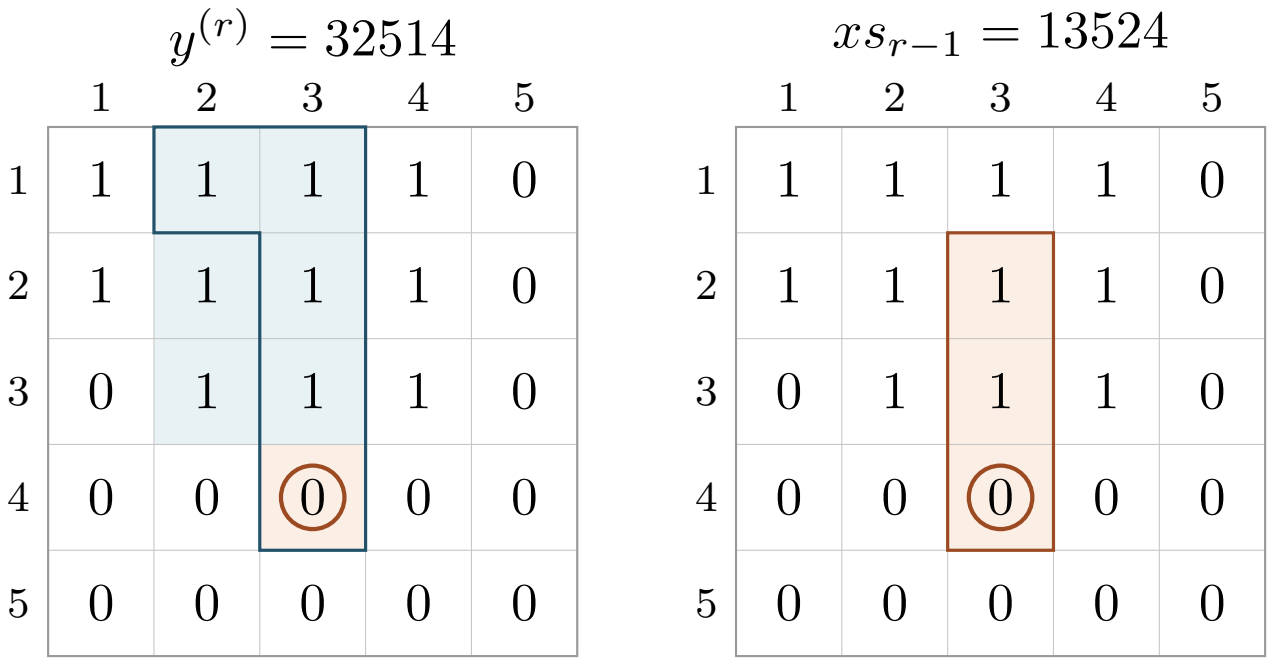
\begin{figure}[ht]
\centering
\begin{tikzpicture}[x=.70cm,y=-.70cm,
every node/.style={font=\small}]

\def\rankgrid{%
  \foreach \k in {0,...,5}{
    \draw[gray!45,very thin] (\k,0)--(\k,5);
    \draw[gray!45,very thin] (0,\k)--(5,\k);
  }
  \draw[gray!80] (0,0) rectangle (5,5);
  \foreach \k in {1,...,5}{
    \node[font=\scriptsize] at ({\k-.5},-.28) {$\k$};
    \node[font=\scriptsize] at (-.28,{\k-.5}) {$\k$};
  }
}

\def\rankrow#1#2{%
  \foreach \val [count=\ii] in {#2}{
    \node at ({\ii-.5},{#1-.5}) {$\val$};
  }%
}

\def\deltaranks{%
  \rankrow{1}{1,1,1,1,0}
  \rankrow{2}{1,1,1,1,0}
  \rankrow{3}{0,1,1,1,0}
  \rankrow{4}{0,0,0,0,0}
  \rankrow{5}{0,0,0,0,0}
}

\begin{scope}
  \fill[pale] (1,0) rectangle (3,3);
  \fill[gold] (2,3) rectangle (3,4);
  \rankgrid
  \deltaranks
  \draw[ink,semithick]
    (1,0)--(3,0)--(3,4)--(2,4)--(2,1)--(1,1)--cycle;
  \draw[warm,thick] (2.5,3.5) circle[radius=.30];
  \node at (2.5,-.85) {$y^{(r)}=32514$};
\end{scope}

\begin{scope}[shift={(6.5,0)}]
  \fill[gold] (2,1) rectangle (3,4);
  \rankgrid
  \deltaranks
  \draw[warm,semithick] (2,1) rectangle (3,4);
  \draw[warm,thick] (2.5,3.5) circle[radius=.30];
  \node at (2.5,-.85) {$xs_{r-1}=13524$};
\end{scope}

\end{tikzpicture}
\caption{From a failed slide to a forbidden adjacent exchange.}
\label{fig:slide-tight}
\end{figure}

We conclude that
\[
 x_b\leq j<x_{q+1}.
\]
By the choice of $r$, we must have $q=r-1$. Hence
\[
 x_{r-1}<x_b\leq j<x_r.
\]
Since $j$ is tight at the cut after position $r-1$,
exchanging $x_{r-1}$ and $x_r$ violates the corresponding
rank inequality. Thus $xs_{r-1}\not\leq w$, as desired.
\end{proof}

\begin{example}
Consider $x=13254$ and $w=34251$ in
Figure~\ref{fig:slide-tight}. The smallest entry of $x$
that starts an ascent is $u=1$. We have
$xs_1=31254\leq w$, but sliding $1$ to position $4$
gives $32514\not\leq w$. Since $x$ has ascents only at positions $1$ and $3$,
we get $p=1$ and hence $y=y^{(1)}=x$.

Since $w=34251$ and $ws_1=43251$, the only transposition
$\tau$ for which $y\tau\leq ws_1$ but $y\tau\not\leq w$
is $\tau=(1,5)$. Thus $b=5$ and $y\tau=43251=ws_1$.
Since $x_b=4$, the first position after $p$ whose entry
is at least $x_b$ is $r=4$, where $x_r=5$.
Both grids in the figure show the rank differences
$\delta_q(j)=r_x(q,j)-r_w(q,j)$ for the original pair $(x,w)$. At cuts $q=2,3$, the exchange $\tau$
replaces $1$ by $4$ in the prefix, whereas $ws_1$
has the same entries in the prefix as $w$.
Since $y\tau\leq ws_1$, all the numbers in the blue
rectangle are positive.

Now consider $y^{(r)}=32514$, obtained by sliding $1$
to position $r=4$, as shown on the left. At cut $q=2$, this replaces $1$ by $2$ in the prefix,
and at cut $q=3$ it replaces $1$ by $5$. The outline marks
the rank counts that decrease at these two cuts.
Recall that $r=4$ is the first position after $p$ with
$x_r\geq x_b$. Thus only the last column of the outlined
region can extend beyond the blue rectangle. In our
example, it does so by a single cell, $(q,j)=(3,4)$,
where we have $\delta_3(4)=0$.

On the right, we exchange the adjacent entries
$x_{r-1}=2$ and $x_r=5$. This decreases the rank counts
at cut $q=3$ for $j=2,3,4$, including the circled zero.
Thus $xs_3=13524\not\leq w$, as desired.
The same tight inequality that prevents the slide
also prevents the adjacent exchange.
\end{example}

\lead{Exchanges across a decreasing run}
In the proof of part (b), we will divide the positions of
$x$ and $w$ into three blocks:
\[
 \underbrace{\cdots}_{1,\ldots,p}
 \ \Big|\,
 \underbrace{\cdots}_{p+1,\ldots,r}
 \ \Big|\,
 \underbrace{\cdots}_{r+1,\ldots,n}.
\]
The middle block of $w$ will be decreasing. We will want
to exchange an entry in the middle block of $x$ with an
entry in the first or last block, while staying below $w$.
The following two observations will help us check that
such exchanges are possible.

First, suppose $w_{p+1}>\cdots>w_r$. Then in checking
whether $x\leq w$, we can omit all cuts strictly between
$p$ and $r$. Indeed, for a fixed $j$, the entries in the
decreasing run that are greater than $j$ precede those
that are at most $j$. Thus, as we move along the run,
$r_w(i,j)$ first stays constant and then increases by
one at each step. Since $r_x(i,j)$ increases by at most
one at each step, $\delta_i(j)$ first weakly increases
and then weakly decreases. Its minimum is therefore
attained at one of the two ends of the run.

It remains to understand what happens at the cuts in
the first and last blocks. The next lemma gives us
a way to increase an entry of the prefix without
violating any of the rank inequalities there.

\begin{lemma}\label{lem:prefix}
Let $x\leq w$, and suppose no rearrangement of the first
$p$ entries of $x$ gives a permutation $y$ with $x<y\leq w$.
Let $a<b$, with $b>a+1$, be such that
\[
 \delta_p(a)=\delta_p(b)=0,\qquad
 \delta_p(j)>0\quad\text{for }a<j<b.
\]
Then $a+1$ occurs in the first $p$ entries of $x$, and every
other entry of this prefix belonging to $(a,b]$ occurs
to its left. Moreover, replacing $a+1$ by any value in
$(a,b]$ absent from the prefix preserves all rank
inequalities at cuts $i\leq p$.
\end{lemma}

\begin{example}
Take $x=31\,|\,24$ and $w=43\,|\,12$, with $p=2$.
The first two entries of $x$ are already decreasing,
so they cannot be rearranged to give a larger permutation.
At cut $2$, the rank differences are
\[
 \begin{array}{c|ccccc}
 j&0&1&2&3&4\\ \hline
 \delta_2(j)&0&1&1&1&0
 \end{array}
\]
Thus we can take $a=0$ and $b=4$. The lemma tells us
that $1$ must come after $3$, and that we can replace
$1$ by either $2$ or $4$. Indeed, both $32$ and $34$
satisfy the rank inequalities at the first two cuts.

Notice that the lemma makes no assertion about subsequent
cuts: exchanging $1$ and $4$ in $x$ gives
$3421\not\leq4312$.
\end{example}

\begin{proof}
Since $\delta_p(a)=0<\delta_p(a+1)$, the prefix of $x$
must contain $a+1$, say in position $c$. Similarly,
$\delta_p(b-1)>0=\delta_p(b)$ implies that the prefix
does not contain $b$.

Let $v$ be the smallest entry in $(a,b]$ occurring
after $a+1$ in the prefix, and put $v=b$ if there
is no such entry.

For $c\leq i\leq p$ and $a<j<v$, none of the entries
$x_{i+1},\ldots,x_p$ belongs to $(a,j]$. Thus the first
$i$ entries of $x$ contain as many values in $(a,j]$
as its first $p$ entries do. The corresponding number
for $w$ can only be smaller at cut $i$ than at cut $p$.
Consequently,
\[
 \delta_i(j)-\delta_i(a)
 \geq\delta_p(j)-\delta_p(a)>0.
\]
Since $\delta_i(a)\geq0$, we have $\delta_i(j)>0$.

If $v<b$, the rectangle corresponding to the exchange
of $a+1$ and $v$ contains only positive rank differences.
We could therefore perform this exchange to obtain
a larger permutation still below $w$, contradicting
our assumption.

Hence $v=b$, so $a+1$ is the last entry of the prefix
belonging to $(a,b]$. Moreover, we have shown that
$\delta_i(j)>0$ whenever $c\leq i\leq p$ and $a<j<b$.
This allows us to replace $a+1$ by any missing value
in $(a,b]$ without violating any rank inequality
at cuts $i\leq p$.
\end{proof}

Reversing both positions and values gives the analogous
statement for a suffix that is maximal under rearrangement.
In this case, $b$ is the first entry of the suffix belonging
to $(a,b]$. Exchanging it with a value in $(a,b]$ absent
from the suffix preserves the rank inequalities at all
cuts in the suffix, including the cut immediately before it.

\begin{proof}[Proof of Theorem~\ref{thm:two-moves}(b)]
If $w_n=n$, then $x_n=n$ as well. Deleting $n$ changes
neither $\ell(w)-\ell(x)$ nor the set $\mathcal R(x,w)$,
so we can work in the smaller symmetric group.
Thus we may assume that the maximal decreasing run
of $w$ starting at $n$ has at least two entries. Write
it as
\[
 w_{p+1}=n>w_{p+2}>\cdots>w_r.
\]
By descent containment, the corresponding entries
$x_{p+1},\ldots,x_r$ of $x$ are also decreasing.

Our goal is to find a value $h$ with $w_r\leq h<n$
such that
\[
 \delta_p(h)=\delta_r(h)=0.
\]
Indeed, these equalities would tell us that the two
decreasing runs contain the same number of entries
greater than $h$. Let $i$ be the unique position in
the run with $w_i>h\geq w_{i+1}$. Since both runs are
decreasing, we would also have $x_i>h\geq x_{i+1}$,
and $\delta_i(h)=0$. Exchanging $w_i$ and $w_{i+1}$
increases $r_w(i,h)$ by one, so this tight inequality
would be violated, giving $x\not\leq ws_i$.

Let $h$ be the largest value less than $n$ for which
$\delta_r(h)=0$. We first show that $h\geq w_r$.
If $r=n$, this is immediate since all values are tight
at cut $n$. Otherwise, by maximality of the decreasing
run, we have $ws_r>w$. As in part (a), smoothness
guarantees the existence of a transposition $\tau$
such that
\[
 x<x\tau\leq ws_r,\qquad x\tau\not\leq w.
\]
The only rank inequalities relaxed on passing from $w$
to $ws_r$ are those at cut $r$ for $w_r\leq j<w_{r+1}$.
At least one of these inequalities must be tight for
$(x,w)$, since a transposition changes each rank count
by at most one. This gives $h\geq w_r$.

It remains to show that $\delta_p(h)=0$. Suppose
$\delta_p(h)>0$, and choose $a<h<b$ such that
\[
 \delta_p(a)=\delta_p(b)=0,\qquad
 \delta_p(j)>0\quad\text{for }a<j<b.
\]
Since $n$ occurs in position $p+1$ of $w$ and $x\leq w$,
neither prefix of length $p$ contains $n$.
Thus $\delta_p(n-1)=0$, giving $b<n$.

We claim that the decreasing run of $x$ contains an entry
$k\in(h,b]$. Indeed, the difference between the numbers
of entries in $(h,b]$ in the two runs is
\[
 \delta_r(b)-\delta_r(h)-\delta_p(b)+\delta_p(h)
 =\delta_r(b)+\delta_p(h)>0.
\]
In particular, there is at least one such entry in the
run of $x$.

Among all permutations $y$ obtained by rearranging
separately the first $p$ and the last $n-r$ entries
of $x$, with $x\leq y\leq w$, choose one that is maximal
in Bruhat order. Note that the rank counts at cuts
$p$ and $r$ have not changed, nor have the entries
in the decreasing run.

By Lemma~\ref{lem:prefix}, the prefix of $y$ contains
$m=a+1$, and every other entry of the prefix in $(a,b]$
precedes $m$. Applying the suffix version of the lemma
to the interval $(h,n]$ at cut $r$, we see that the
suffix contains $n$. Recall also that the middle block
contains $k\in(h,b]$. Thus we have
\[
 \underbrace{\cdots\ m\ \cdots}_{\text{prefix}}
 \ \Big|\,
 \underbrace{\cdots\ k\ \cdots}_{\text{decreasing run}}
 \ \Big|\,
 \underbrace{\cdots\ n\ \cdots}_{\text{suffix}},
 \qquad m=a+1\leq h<k<n.
\]

We can exchange $m$ and $k$ and stay below $w$.
Indeed, Lemma~\ref{lem:prefix} guarantees that no rank
inequality at a cut $i\leq p$ is violated. The rank
counts at cuts $i\geq r$ do not change, since both
entries occur among the first $r$ positions. Finally,
we can omit the cuts strictly between $p$ and $r$,
since the corresponding run of $w$ is decreasing.

The exchange of $m$ and $k$ is in fact a Bruhat cover.
Indeed, by Lemma~\ref{lem:prefix}, no entry of the prefix
after $m$ belongs to $(m,k)$, and all entries in the
decreasing run preceding $k$ are greater than $k$.

Similarly, we can exchange $k$ and $n$ and stay below
$w$. This time we use the suffix version of
Lemma~\ref{lem:prefix} to check the rank inequalities
at cuts $i\geq r$.

However, we cannot perform both exchanges of positions
in either order. Starting with $(m,k,n)$, the two orders
give
\[
 (m,k,n)\longmapsto(k,m,n)\longmapsto(k,n,m)
\]
and
\[
 (m,k,n)\longmapsto(m,n,k)\longmapsto(n,m,k).
\]
The first violates the tight inequality at $(r,h)$,
since we lose the entry $m\leq h$ from the first $r$
positions. The second puts $n$ in the first $p$ positions,
which is impossible for a permutation below $w$.

Since $x\leq y\leq w$, the pair $(y,w)$ is smooth.
We have found two transpositions of $y$ satisfying
the hypotheses of \eqref{eq:two-orders}, but neither
order of applying them stays below $w$. This is a
contradiction.
\end{proof}

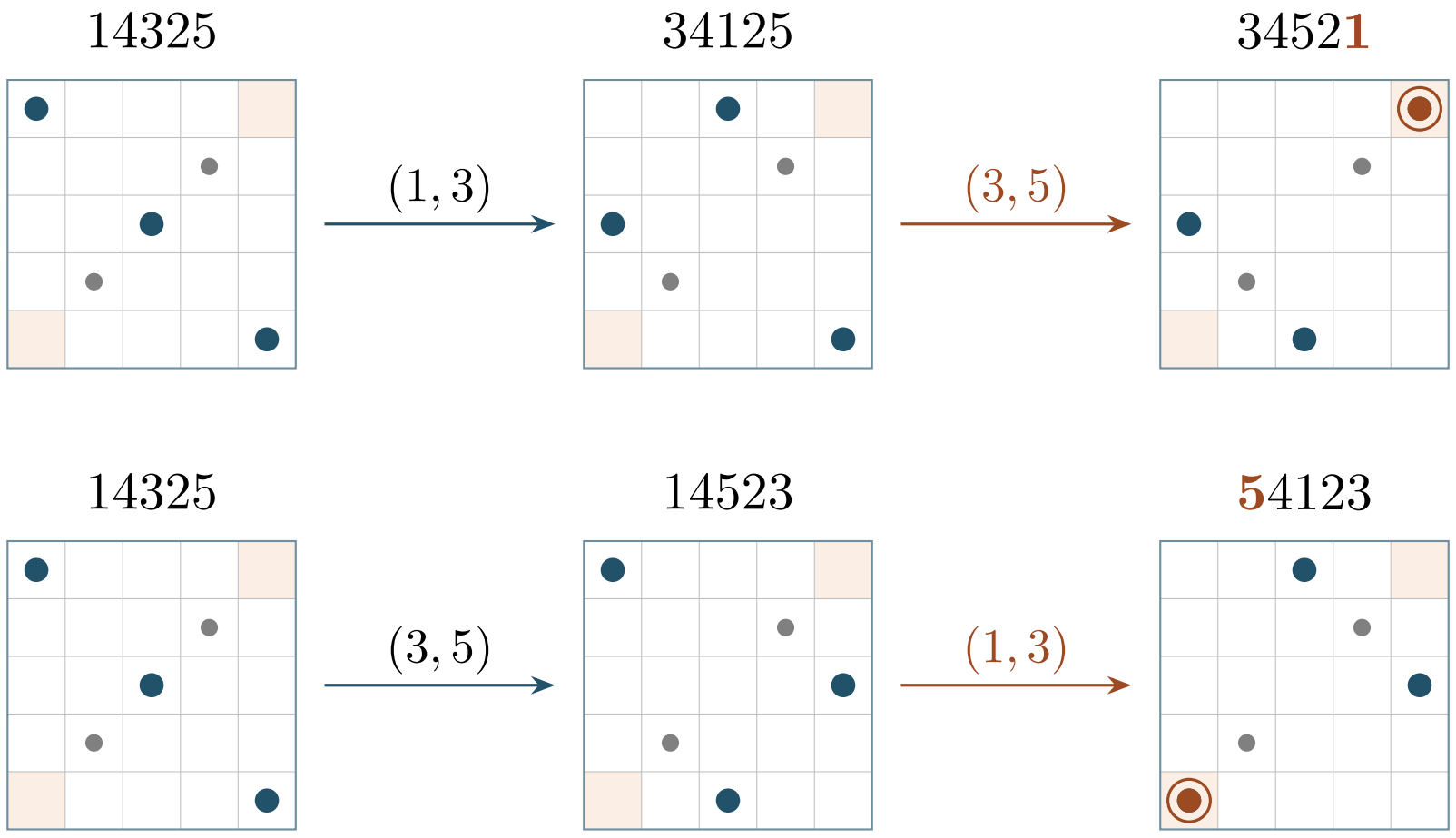
\begin{figure}[ht]
\centering
\begin{tikzpicture}[x=.42cm,y=-.42cm,
  change/.style={-{Stealth[length=5pt]},semithick,draw=ink},
  swapname/.style={midway,above,font=\small,inner sep=2pt}]

\newcommand{\smallperm}[4]{%
  \begin{scope}[shift={(#1,#2)}]
    \fill[gold] (0,4) rectangle (1,5) (4,0) rectangle (5,1);
    \foreach \k in {1,...,4}{
      \draw[gray!50,very thin] (\k,0)--(\k,5);
      \draw[gray!50,very thin] (0,\k)--(5,\k);
    }
    \draw[ink!65,thin] (0,0) rectangle (5,5);
    \foreach \val [count=\pos] in {#4}{
      \ifodd\pos
        \fill[ink] ({\pos-.5},{\val-.5}) circle[radius=2.5pt];
      \else
        \fill[gray] ({\pos-.5},{\val-.5}) circle[radius=1.8pt];
      \fi
    }
    \node at (2.5,-.85) {$#3$};
  \end{scope}%
}

\smallperm{0}{0}{14325}{1,4,3,2,5}
\smallperm{10}{0}{34125}{3,4,1,2,5}
\smallperm{20}{0}{3452\textcolor{warm}{\mathbf{1}}}{3,4,5,2,1}

\smallperm{0}{8}{14325}{1,4,3,2,5}
\smallperm{10}{8}{14523}{1,4,5,2,3}
\smallperm{20}{8}{\textcolor{warm}{\mathbf{5}}4123}{5,4,1,2,3}

\draw[change] (5.5,2.5)--node[swapname] {$(1,3)$} (9.5,2.5);
\draw[change,warm] (15.5,2.5)--node[swapname,text=warm]
  {$(3,5)$} (19.5,2.5);
\draw[change] (5.5,10.5)--node[swapname] {$(3,5)$} (9.5,10.5);
\draw[change,warm] (15.5,10.5)--node[swapname,text=warm]
  {$(1,3)$} (19.5,10.5);

\foreach \X/\Y in {24.5/.5,20.5/12.5}{
  \fill[warm] (\X,\Y) circle[radius=2.5pt];
  \draw[warm,semithick] (\X,\Y) circle[radius=4.4pt];
}

\end{tikzpicture}
\caption{Performing the two exchanges in either order.
The larger dots mark the entries in positions $1,3,5$.
A permutation lies below $45312$ precisely when both shaded
corners are empty.}
\label{fig:two-orders}
\end{figure}

\begin{example}\label{ex:two-orders}
Let us see what can go wrong without the smoothness
assumption. Take
\[
 x=1\mid432\mid5,\qquad w=4\mid531\mid2,
\]
where the bars mark the decreasing run of $w$ starting
at $5$. Here $P_{x,w}(q)=1+q^2$.

The rank criterion is particularly simple in this example.
A permutation lies below $w$ if and only if its first entry
is not $5$ and its last entry is not $1$. Indeed, the rank
inequalities at cuts $2$ and $3$ are automatic.

Now follow the proof of part~(b), with $p=1$ and $r=4$.
Among the values $1,2,3,4$, only $4$ is tight at cut $p$
and only $1$ is tight at cut $r$. Thus no value $h$ with
$w_r\leq h<n$ is tight at both ends of the run.

In the notation of the proof, we have $h=1$, $a=0$
and $b=4$. Thus $m=a+1=1$, and we can take $k=3$.
Consider the transpositions $\sigma=(1,3)$ and
$\tau=(3,5)$, exchanging $m$ with $k$ and $k$ with $5$,
respectively. Both give covers of $x$ below $w$.
What happens if we perform both exchanges?
As Figure~\ref{fig:two-orders} shows, in one order
we put $1$ last, and in the other we put $5$ first.
Thus neither order stays below $w$, in violation
of \eqref{eq:two-orders}.

In fact, both conclusions of Theorem~\ref{thm:two-moves}
fail. The two ascents of $x$ give
\[
 xs_1=41325\leq w,\qquad xs_4=14352\leq w,
\]
while the two descents of $w$ give
\[
 ws_2=43512\geq x,\qquad ws_3=45132\geq x.
\]
\end{example}

\section{Open questions}

Along a saturated Bruhat chain ending at $w$, the coefficients
of $C_w$ decrease weakly to one \cite{Irving,BM,Plaza}.
We conjecture that the same holds for $A_w$, with strict
decreases at exactly the same steps.

\begin{conjecture}[Monotonicity]\label{conj:monotonicity}
For every positive basis, we have $a_{u,w}\geq a_{v,w}$
whenever $u\leq v\leq w$ in Bruhat order. In particular,
$a_{u,w}\geq 1$ for every $u\leq w$.
\end{conjecture}

\begin{conjecture}[Where are the equalities in monotonicity?]\label{conj:equalities}
For every positive basis and every $u\leq v\leq w$ we have
\[
 a_{u,w}=a_{v,w}\qquad\Longleftrightarrow\qquad
 P_{u,w}(1)=P_{v,w}(1).
\]
\end{conjecture}

For $v=w$ the reverse implication is Theorem~\ref{thm:local}.
Both conjectures hold if $(u,w)$ is smooth or $w$ avoids $2341$
or $4123$, by Theorems~\ref{thm:local} and~\ref{thm:avoid2341}.
They also hold if $u,w$ differ only by rearranging at most seven
consecutive values or positions. Indeed, every $v\in[u,w]$ then
lies in the same parabolic coset, so Corollary~\ref{cor:shuffle}
applies throughout the interval.

Take $w=56781234$ as in Example~\ref{ex:two-parameters}, and let
$u=s_5s_7$ and $v=s_2s_7$. All four KL coefficients below are $76$.
In a general positive basis we get
\[
 \begin{aligned}
 [u]A_w=[us_4]A_w&=76+t_2,\\
 [v]A_w=[vs_4]A_w&=76.
 \end{aligned}
\]
Since $s_4$ is a right descent of $w$, we have $A_ws_4=A_w$,
which explains the equality in each row. The coefficients of
the incomparable $u$ and $v$, however, need not agree.

We checked both conjectures through $S_8$. By KL monotonicity,
each term added to $C_w$ in Theorem~\ref{thm:cube} can only
increase $a_{u,w}-a_{v,w}$ for $u\leq v\leq w$. This proves
monotonicity throughout the cube, so for the equalities it
suffices to check covers. For the $38$ permutations $w$ for which
$A_w$ varies, we found $92{,}493$ triples $u\lessdot v\leq w$
for which the difference depends on a parameter. In every case
$P_{u,w}(1)>P_{v,w}(1)$.

\begin{conjecture}[Minimality of the KL basis]
\label{conj:kl-extremality}
For every positive basis, $A_w-C_w$ is a nonnegative
linear combination of the KL elements $C_v$ with $v<w$.
\end{conjecture}

The minimality conjecture would give
\[
 a_{u,w}-a_{v,w}\geq P_{u,w}(1)-P_{v,w}(1)\qquad (u\leq v\leq w)
\]
by KL monotonicity. This would prove Conjecture~\ref{conj:monotonicity}
and the forward implication in Conjecture~\ref{conj:equalities}.

\begin{conjecture}[Full positivity]\label{conj:full}
Every positive basis is fully positive.
\end{conjecture}

By Theorem~\ref{thm:cube}, the minimality and full positivity
conjectures hold for $n\leq 8$.

\begin{question}\label{q:parity}
If the left $W$-graph of a positive basis is bipartite,
must the basis be the KL basis?
\end{question}

Our proof of Theorem~\ref{thm:parity} uses both $W$-graphs.
However, for $n\leq 8$ either graph suffices, since every
nonzero parameter introduces an arrow connecting permutations
of the same length parity in each graph.

\appendix
\section{Checking the finite classification}\label{sec:certificate}

\subsection{The parameter space}\label{subsec:generator-check}

We explain how to search for positive bases other than the
KL basis, starting with small $n$ and increasing the rank.
For each $n$, we write an unknown positive basis in the
form \eqref{eq:change}. The restrictions established in
Section~\ref{sec:small} rule out many pairs $(v,w)$.
We discard every simultaneous star orbit containing such
a pair, and introduce one parameter $t_i$ for each remaining
orbit $\mathcal O_i$, setting $X_{v,w}=t_i$ for
$(v,w)\in\mathcal O_i$.

We then use generator positivity to obtain inequalities
on these parameters. If all parameters are forced to be
zero, the KL basis is the unique positive basis in $S_n$,
and we proceed to the next value of $n$. This happens
through $S_7$. In $S_8$ nine parameters survive, and we
determine the range of each of them.

Let $M$ be the matrix of left or right multiplication by
$b_s$ in the KL basis. We compute these matrices using
the standard recursion for KL polynomials and the
generator formula \cite{KL}.

For every $n\leq 8$, the computation
gives two useful observations:
\begin{itemize}
\item No permutation appears both as a first entry and as
a second entry among the pairs in the remaining orbits.
\item There is no arrow in either KL $W$-graph from a
permutation appearing as a first entry to one appearing
as a second entry. 
\end{itemize}
Thus $X^2=XMX=0$, and the generator matrix
in the new basis is
\[
 (I+X)^{-1}M(I+X)=M+MX-XM.
\]
In particular, its entries are linear in the parameters.
The coefficient of $t_i$ in entry $(z,w)$ is
\[
 \sum_{\{v:(v,w)\in\mathcal O_i\}}M_{z,v}
 -
 \sum_{\{u:(z,u)\in\mathcal O_i\}}M_{u,w}.
\]

Most parameters are eliminated by finding two entries
of the form $kt_i$ and $-k't_i$, with $k,k'>0$.
For example, in $S_6$, for the parameter $t$ corresponding
to the pair $(154326,456123)$, we get
\[
\begin{aligned}
 [A_{514326}](A_{456123}b_1)&=t,\\
 [A_{154326}](A_{451623}b_3)&=-t.
\end{aligned}
\]
Nonnegativity forces $t=0$.

This eliminates all parameters through $S_7$ and all but
thirteen in $S_8$. Four more are eliminated by substituting
the zeros already obtained into the remaining inequalities.
For example, let $a,b,c$ correspond to the orbits represented by
\[
 (16543287,56781342),\quad
 (16543287,56781234),\quad
 (15643287,45681237),
\]
respectively. The preceding argument gives $a=c=0$.
We also have
\[
\begin{aligned}
 [A_{16543827}](A_{56781234}b_6)&=b-a, \;\;\;
 [A_{16543287}](b_4A_{46781235})&=c-b.
\end{aligned}
\]
Thus $0=a\leq b\leq c=0$, giving $b=0$.
The other three parameters are eliminated in the same way.
The following table summarizes the computation.

\begin{center}\small
\begin{tabular}{c r rr rr r}
\toprule
 & &\multicolumn{2}{c}{After star operations}
 &\multicolumn{2}{c}{Forced to zero}&\\
\cmidrule(lr){3-4}\cmidrule(lr){5-6}
$n$&Allowed pairs&Pairs&Orbits&Directly&By comparison&Remaining\\
\midrule
$1$--$4$&0&0&0&0&0&0\\
5&36&0&0&0&0&0\\
6&1,012&2&2&2&0&0\\
7&24,238&74&26&26&0&0\\
8&629,076&2,744&306&293&4&9\\
\bottomrule
\end{tabular}
\end{center}

Substituting the forced zeros into the original generator
matrices leaves the nine parameters of Table~\ref{tab:orbits}.
On each side, the nonconstant entries are of the form
\[
 1-t_i,\qquad 2t_i,\qquad 1+t_i,
\]
occurring $79$, $80$, and $79$ times, respectively.
The first two forms occur for every $i$. Thus generator
positivity is equivalent to $0\leq t_i\leq 1$ for all $i$,
with no further restrictions.

\subsection{Graded products}\label{subsec:graded-check}

We now show how to check full positivity throughout the cube.
In this subsection we work in the Hecke algebra over $\R[q^{1/2},q^{-1/2}]$. Write $C_w$ for the graded KL
element and put
\[
 h_z(x,y)=[C_z](C_xC_y).
\]
By KL positivity \cite{EW}, these polynomials have nonnegative
Laurent coefficients in $q^{1/2}$. All inequalities below
are understood in this sense.

Let $U$ and $V$ be the sets of second and first entries,
respectively, of the pairs in the nine orbits.
The computation establishes the following three facts:
\begin{enumerate}[label=(\roman*)]
\item $h_w(a,y)=0$ for $a\in V$, $w\in U$ and every $y$.
\item For $x\in U$ and fixed $v,y$, at most one pair $(v,w)$
in the nine orbits has $h_w(x,y)\ne0$.
\item For $x\in U$, $(v,w)\in\mathcal O_i$ and every $y$,
we have
\begin{equation}\label{eq:certificate}
 h_v(x,y)+\sum_{\{a:(a,x)\in\mathcal O_i\}}h_v(a,y)
 \geq h_w(x,y).
\end{equation}
\end{enumerate}

Let us see why these checks suffice. Expanding $A_xC_y$
in the KL basis and changing back using $(I+X)^{-1}=I-X$,
we obtain by (i)
\[
\begin{aligned}
 [A_v](A_xC_y)
 ={}&h_v(x,y)
 +\sum_j t_j\sum_{\{a:(a,x)\in\mathcal O_j\}}h_v(a,y)\\
 &-\sum_i t_i\sum_{\{w:(v,w)\in\mathcal O_i\}}h_w(x,y).
\end{aligned}
\]
For $x\in U$, condition (ii) leaves at most one nonzero
subtraction term, say $t_i h_w(x,y)$. Dropping the
nonnegative contributions from the other parameters,
we obtain the lower bound
\[
 h_v(x,y)+t_i
 \left(\sum_{\{a:(a,x)\in\mathcal O_i\}}h_v(a,y)-h_w(x,y)\right).
\]
This is nonnegative at $t_i=0$ by KL positivity and at
$t_i=1$ by (iii), and hence for every $t_i\in[0,1]$.
Expanding $A_y$ as a nonnegative linear combination of KL
elements now gives positivity of $A_xA_y$ whenever $x\in U$.
Since inversion reverses the order of multiplication and
permutes the nine orbits (and hence the parameters of the
cube), the case $y\in U$ reduces to the case $x\in U$.

Finally, if $x,y\notin U$, then $A_xA_y=C_xC_y$.
Its coefficients in the new basis weakly decrease as
the parameters increase. Since they are nonnegative
at the $2$-canonical vertex $\mathbf t=(1,\ldots,1)$
\cite[Proposition~4.2(6) and \S5.6]{JW}, they are
nonnegative throughout the cube.

\section*{Acknowledgments}
The author was supported by a Simons Foundation International grant
administered by the Simons Foundation, SFI-MPS-TSM-00013120.

\end{document}